\documentclass[10pt]{amsart}
\usepackage{latexsym}
\usepackage{amsmath}
\usepackage{amssymb}
\usepackage{mathrsfs}
\usepackage{graphicx}
\usepackage{color}
\usepackage{pgfpages}
\usepackage{ifthen}
\usepackage{newunicodechar}
\newunicodechar{，}{,}
\usepackage{leftidx}
\usepackage{amsthm}
\IfFileExists{tensor.sty}{\usepackage{tensor}}{}
\usepackage[T1]{fontenc}
\usepackage{lmodern}
\usepackage[utf8]{inputenc}
\usepackage{mathtools}
\usepackage{comment}
\IfFileExists{dsfont.sty}{\usepackage{dsfont}}{}
\usepackage{cite}
\usepackage[shortlabels]{enumitem}
\usepackage{aliascnt}
\usepackage[hypertexnames=false,bookmarks=true,pdfstartview=FitH, pdfborder={0 0 0}, colorlinks=true,citecolor=red, linkcolor=blue]{hyperref}
\IfFileExists{bbm.sty}{\usepackage{bbm}}{}
\usepackage{nicefrac}

\theoremstyle{plain}
\newtheorem{thm}{Theorem}[section]
\newaliascnt{cor}{thm}
\newaliascnt{prop}{thm}
\newaliascnt{lem}{thm}
\newtheorem{cor}[cor]{Corollary}
\newtheorem{prop}[prop]{Proposition}
\newtheorem{lem}[lem]{Lemma}
\aliascntresetthe{cor}
\aliascntresetthe{prop}
\aliascntresetthe{lem} 
\theoremstyle{definition}
\newaliascnt{defn}{thm}
\newaliascnt{asu}{thm}
\newaliascnt{con}{thm}

\newtheorem{asu}[asu]{Assumption}

\aliascntresetthe{defn}
\aliascntresetthe{asu}
\aliascntresetthe{con}
\newcounter{stp}
\newcounter{stpi}
\newcounter{stpci}
\newcounter{stpiii}

\theoremstyle{plain}
\newaliascnt{rem}{thm}
\newaliascnt{exa}{thm}
\newaliascnt{masu}{thm}
\newaliascnt{nota}{thm}
\newaliascnt{sett}{thm}
\newtheorem{rem}[rem]{Remark}

\aliascntresetthe{rem}
\aliascntresetthe{exa}
\aliascntresetthe{masu}
\aliascntresetthe{nota}
\aliascntresetthe{sett}
\numberwithin{equation}{section}

\setlist[enumerate]{font = \normalfont}

\newcommand {\Z}	{\mathbb{Z}}

\newcommand {\R}	{\mathbb{R}}

\newcommand {\E}	{\mathbb{E}}

\newcommand {\T}	{\mathbb{T}}

\renewcommand{\d}{\, \mathrm{d}}

\renewcommand{\H}{\mathrm{H}}
	\newcommand{\dk}[1]{\partial_{#1}}
	\newcommand{\dt}{\dk{t}}

	\newcommand{\eps}{\varepsilon}
	\renewcommand{\phi}{\varphi}
	
	\renewcommand{\bar}[1]{\overline{#1}}

	\newcommand{\vtilde}{\tilde{v}}

	\renewcommand{\div}{\mathrm{div} \, }
	\newcommand{\rC}{\mathrm{C}}
	\newcommand{\rL}{\mathrm{L}}
	\newcommand{\rW}{\mathrm{W}}
	\newcommand{\rH}{\H}
   
	\newcommand{\rB}{\mathrm{B}}

    \theoremstyle{definition}

	\newcommand{\rX}{\mathrm X}

\title[Hydrostatic limit of 2D compressible flows]{Global justification of the hydrostatic limit for two-dimensional
compressible flows with large initial data}

\author{Lin Ma}
\address{State Key Laboratory of Mathematical Sciences, Academy of Mathematics and Systems Science,
Chinese Academy of Sciences, Beijing 100190, China}
\email{malin.cnu@foxmail.com}

\author{Tarek Z\"{o}chling}
\address{Technische Universit\"{a}t Darmstadt,
Schlo\ss{}gartenstra{\ss}e 7, 64289 Darmstadt, Germany.}
\email{zoechling@mathematik.tu-darmstadt.de}

\newcommand{\norm}[1]{\|#1\|}

\begin{document}
\begin{abstract}
This article establishes the global hydrostatic limit of the two-dimensional compressible Navier-Stokes equations. It is shown that, for smooth matched initial data, the solution converges strongly to the solution of the two-dimensional compressible primitive equations. Importantly, no smallness of the initial data is assumed.
\end{abstract}
\keywords{Hydrostatic limit, global 
convergence of strong solutions，large data, compressible primtive equations. \\
Tarek Z\"ochling gratefully acknowledge the support by the Deutsche Forschungsgemeinschaft (DFG) through the Research Unit FOR~5528. 
Lin Ma gratefully acknowledges support from the National Postdoctoral Researcher Program of China (Grant No. GZB20260737). %Lin Ma acknowledges financial support from the China Postdoctoral Science Foundation (Grant No. 
}
\maketitle

\section{Introduction}
\noindent
Geophysical flows in the atmosphere and the ocean are characterized by
a separation of scales, with typical vertical scales much smaller than
horizontal ones. The ratio of the vertical to the horizontal scale is
called the \emph{aspect ratio}. When the Navier-Stokes equations are
scaled on a domain reflecting this anisotropy, formally setting the
aspect ratio to zero yields the \emph{primitive equations}. Their
ability to describe large-scale motion in the atmosphere and the ocean
gives them a central role in geophysical fluid dynamics, from numerical
weather prediction to the modeling of ocean circulation.
\medskip

\noindent
In this article, we justify the small aspect ratio limit for the
two-dimensional compressible Navier-Stokes equations. For matched smooth
initial data of arbitrary size, we prove global strong convergence to the
compressible primitive equations.
Our approach consists of two steps. First, we apply Angenent's parameter
trick to show that the global strong solution of the limiting system
obtained in~\cite{MZ} is smooth for smooth compatible initial data.
Second, we derive acoustic estimates for the logarithmic density
difference and recover the unweighted vertical velocity error from the
continuity equation. For a detailed descritbtion of the result and methods we refer to \autoref{maintheorem}.
\medskip

\noindent
We now place this result in the context of earlier work on the hydrostatic
limit. Ersoy, Ngom and Sy~\cite{ersoy} gave a formal derivation of the
compressible primitive equations from the three-dimensional Navier-Stokes
equations. Gao, Ne\v{c}asov\'a and Tang~\cite{Gao} proved convergence
by a relative energy argument under the assumption that the density of
the approximating Navier-Stokes solutions remains vertically independent
throughout the evolution. Liu and Titi~\cite{liu} justified the limit
locally in time for a system in which the viscous force in the momentum
balance is weighted by the density. In the two-dimensional setting
considered here, the dynamic viscosities are constant and the approximating
density may vary in the vertical direction for positive times. The present result thus constitutes an important step towards a
rigorous understanding of the hydrostatic limit for compressible flows.
\medskip

\noindent
For \emph{incompressible flows}, the rigorous justification of the
hydrostatic limit goes back to Az\'erad and Guill\'en~\cite{AzeradGuillen},
who proved convergence in the framework of weak solutions. Building on the
global well-posedness of the three-dimensional primitive equations
established by Cao and Titi~\cite{cao2007}, Li and Titi~\cite{LiTiti2019}
proved strong convergence globally and uniformly in time. Furukawa
et al.~\cite{FurukawaEtAl} obtained strong convergence in maximal
$\rL^p$-$\rL^q$ regularity norms. In~\cite{FurukawaEtAl2025}, the same
authors showed how the scaling of the vertical viscosity leads to three
different limits. These are the primitive equations with full viscosity, the
primitive equations with only horizontal viscosity, and the two-dimensional
Navier-Stokes equations.
For a two-dimensional strip with no-slip boundaries, Paicu, P.~Zhang and
Z.~Zhang~\cite{PaicuZhangZhang2020} justified the hydrostatic limit with
only vertical viscosity for small data analytic in the horizontal variable.
\medskip

\noindent
We next recall the main existence and well-posedness results for the
compressible primitive equations. Lions, Temam and Wang~\cite{LTW1992}
initiated the mathematical analysis of the atmospheric primitive equations
in pressure coordinates and proved global existence of weak solutions in
this formulation. In physical coordinates, Ersoy and Ngom~\cite{ErsoyNgom2012}
proved global weak existence for a simplified two-dimensional atmospheric
model. In three dimensions, Liu and Titi~\cite{liu:weak} and Wang, Dou and
Jiu~\cite{wang} proved global existence of weak solutions for models with
density-dependent viscosities that degenerate at vacuum. For constant
viscosities, Hieber and Mucha~\cite{HieberMucha2026} recently established
global existence of finite-energy weak solutions for the barotropic
pressure law $p(\varrho)=\varrho^\gamma$ with $\gamma>2$.
\medskip

\noindent
For strong solutions, Liu and Titi~\cite{liu2021} established local
well-posedness in three dimensions, treating strictly positive densities
in the presence of gravity and allowing vacuum in the absence of gravity.
In their work on the zero Mach number limit~\cite{liu2020}, they also
constructed global strong solutions close to incompressible flows for
well-prepared initial data. Hieber, Iida, Roy and Z\"ochling~\cite{HIRZ:25}
introduced hydrostatic Lagrangian coordinates based on the vertical average
of the horizontal velocity. This approach yields local strong well-posedness
for large data and, in the isothermal case with gravity, global strong
well-posedness for small perturbations of equilibrium. As similar approach is discussed in \cite{BaErsoyNgom2026}. In a separate
work~\cite{BaErsoyNgomEnergy2026}, they used hydrostatic balance to derive
an augmented energy identity for the barotropic system with gravity and
identified cancellations specific to the quadratic and isothermal pressure
laws.
In two dimensions, Wang and Jiu~\cite{WangJiu2026} established global
strong well-posedness for a model with density-dependent viscosities and large
initial data. For the constant-viscosity system considered
here, we established, jointly with Hieber and Jiu~\cite{MZ}, global strong
well-posedness for initial data of arbitrary size with density bounded away
from zero. For the full heat-conducting system with gravity,
Z\"ochling~\cite{Z:heat} proved global strong well-posedness for sufficiently small perturbations of a hydrostatic
equilibrium and in~\cite{Z:coupledJMPA} local strong
well-posedness for a system coupling a compressible atmosphere to an
incompressible ocean and global strong well-posedness for sufficiently
small initial data.
\medskip

\noindent
The article is organized as follows. In \autoref{maintheorem}, we derive
the scaled Navier-Stokes equations, introduce the limiting system and
state the main results. In \autoref{secregCPE}, we use Angenent's
parameter trick in hydrostatic Lagrangian coordinates to prove smoothness
of the limiting solution. In \autoref{sec:acoustic2d}, we derive the
acoustic equation for the logarithmic density error and estimate the
unweighted vertical velocity error using the continuity equation.
Finally, in \autoref{sec:limit2d-proof}, we combine the acoustic and
weighted velocity estimates to close the bootstrap on the prescribed
time interval and prove \autoref{thm:limit2d}.

 \section{Preliminaries and Main Result}\label{maintheorem} 
\noindent
\noindent
We start by introducing the small aspect ratio limit for the two
dimensional Navier-Stokes equations.
For this purpose, we introduce the \emph{characteristic height}
$\mathrm H>0$ and the \emph{characteristic length} $\mathrm L$. 
We then define the domain $\Omega_{\rH}= \T_\rL\times(0,\rH)$ with boundary $\partial\Omega_{\rH}=\T_L\times\{0,\rH\}$, where $\T_\rL$ denotes the $\rL$-periodic torus. We study the behavior of the compressible Navier-Stokes equations in the scaling regime where
$\mathrm{H} \ll \mathrm{L}$. For this purpose, consider the density $\mathrm R \colon \Omega_{\rH} \to \R$, the velocity $\mathrm U=(\mathrm V, \mathrm W) \colon \Omega_{\rH} \to \R^2$,
where $\mathrm V$ and $\mathrm W$ denote horizontal and vertical velocities,
respectively, and the pressure $\mathrm P \colon \Omega_{\rH} \to \R$. Assume the linear pressure law $\mathrm P=c^2 \mathrm R$, which corresponds to
the isothermal ideal gas law, with $c>0$ denoting the isothermal sound speed. Following \cite{bresch2018}, the two dimensional anisotropic
compressible Navier-Stokes equations are given by
\[
\left\{
\begin{aligned}
\partial_t \mathrm R+\nabla\cdot(\mathrm R \mathrm U)&=0,
&&\text{in }\Omega_{\rH},\quad t>0,\\
\mathrm R\bigl(\partial_t \mathrm U+ \mathrm U\cdot\nabla  \mathrm U\bigr)
-\div ( \mathrm A \nabla \mathrm  U ) +\nabla \mathrm  P&=0,
&&\text{in }\Omega_{\rH},\quad t>0,\\
\mathrm P&=c^2 \mathrm R,
&&\text{in }\Omega_{\rH},\quad t>0,\\
\partial_y \mathrm V=\mathrm W&=0,
&&\text{on }\partial\Omega_{\rH},\quad t>0,\\
\mathrm R(0)= \mathrm R_0,\quad \mathrm U(0)&=(\mathrm V_0, \mathrm W_0),
&&\text{in }\Omega_{\rH}.
\end{aligned}
\right.
\]
Here $\mathrm A = \mathrm{diag}(\mu_x,\mu_y)$, where $\mu_x, \mu_y>0$ denote the viscosity coefficients, captures the anisotropy by assuming the scaling
\(
\mu_y=(\mathrm H/ \mathrm L)^2\mu_x,
\)
as in \cite{AzeradGuillen,Gao,LiTiti2019,liu}.
In addition, the boundary conditions are chosen to match the
asymptotics of the problem. Specifically, in the vertical direction
we assume impermeable walls, represented by $\mathrm W=0$ and in the horizontal
direction we assume free slip, given by $\partial_y \mathrm V=0$ on both
boundaries, respectively.
We now introduce the \emph{aspect ratio} $\eps>0$ by
\[
\eps=\frac{\rH}{\rL}.
\]
Following the nondimensionalization in \cite{ersoy}, we introduce
a characteristic density $\mathrm R_*>0$, the typical horizontal and
vertical velocity scales $\mathrm V_*,\mathrm W_*>0$, and the characteristic time
scale $\mathrm T_*>0$, chosen such that
\[
\mathrm W_*=\eps \mathrm V_* \ \text{ and } \
\mathrm T_*=\frac{\rL}{\mathrm V_*}=\frac{\rH}{\mathrm W_*}.
\]
With this in mind, we normalize the horizontal coordinate by $\rL$ and the vertical
coordinate by $\rH$, and define the normalized unknowns by
\[
\begin{aligned}
\varrho^\eps\left(\frac{t}{\mathrm T_*},\frac{x}{\rL},\frac{y}{\rH}\right)
=\frac{\mathrm R(t,x,y)}{\mathrm R_*},\quad
v^\eps\left(\frac{t}{\mathrm T_*},\frac{x}{\rL},\frac{y}{\rH}\right)
=\frac{\mathrm V(t,x,y)}{\mathrm V_*}\ \text{ and } \
w^\eps\left(\frac{t}{\mathrm T_*},\frac{x}{\rL},\frac{y}{\rH}\right)
=\frac{\mathrm W(t,x,y)}{\mathrm W_*}.
\end{aligned}
\]
The pressure law yields the normalized relation
\(
p^\eps=({c^2}/{\mathrm V_*^2})\varrho^\eps.
\)
The identity $\mathrm V_*/\rL=\mathrm W_*/\rH=1/ \mathrm T_*$ ensures that the time
derivative and both transport terms have the same characteristic
scale. 
For simplicity of the notation, we choose $\mathrm V_*=c=1$, $\mathrm T_*=\rL,$
and assume
\[
\mu_x=\mathrm R_*\rL.
\]
Thus, when $\mu_y = \eps^2 \mu_x$, both normalized viscosity coefficients equal one.
Writing $(t,x,y)$ again for the normalized
variables, the normalized domain is then given by $\Omega=\T\times(0,1)$ with boundary $\partial\Omega=\T\times\{0,1\}$.
Dividing the horizontal momentum equation by $\mathrm R_* \mathrm V_*^2/\rL$
and the vertical momentum equation by $\mathrm R_*\mathrm V_*^2/\rH$, we obtain
the normalized system, given by
\begin{equation}\tag{\textcolor{blue}{$\eps$-CNS}}\label{eq:epsCNS}
\left\{
\begin{aligned}
\partial_t \varrho^\eps +\nabla\cdot( \varrho^\eps  u^\eps)&=0,
&&\text{in }\Omega\times(0,T),\\
 \varrho^\eps (\partial_tv^\eps+u^\eps\cdot\nabla v^\eps)
-\Delta v^\eps+\partial_x p^\eps&=0,
&&\text{in }\Omega\times(0,T),\\
\eps^2\bigl[ \varrho^\eps (\partial_tw^\eps
+u^\eps\cdot\nabla w^\eps)-\Delta w^\eps\bigr]
+\partial_yp^\eps&=0,
&&\text{in }\Omega\times(0,T),\\
p^\eps&= \varrho^\eps ,
&&\text{in }\Omega\times(0,T),\\
\partial_yv^\eps=w^\eps&=0,
&&\text{on }\partial\Omega\times(0,T),\\
 \varrho^\eps (0)=\varrho^\eps_0,\quad u^\eps(0)&=(v^\eps_0,w^\eps_0).
\end{aligned}
\right.
\end{equation}
Here $0<T< \infty$ is a fixed given finite time and the initial data are related by
\[
\begin{aligned}
\varrho^\eps_0\left(\frac{x}{\rL}, \frac{y}{\rH}\right)
=\frac{ \mathrm R_0(x,y)}{\mathrm R_*},\quad
v^\eps_0\left(\frac{x}{\rL},\frac{y}{\rH}\right)
=\mathrm V_0(x,y) \ \text{ and } \
w^\eps_0\left(\frac{x}{\rL},\frac{y}{\rH}\right)
=\frac{\mathrm W_0(x,y)}{\eps}.
\end{aligned}
\]
Our aim is to study the limit of the small aspect ratio $\eps\to0$.
Denoting the limiting density by $\varrho$ and the limiting velocity by $u =(v,w)$, we formally obtain the following system when passing the limit $\eps \to 0$ given by
\begin{equation}\tag{\textcolor{blue}{CPE}}\label{eq:CPE}
\left\{
\begin{aligned}
\partial_t\varrho+\nabla\cdot(\varrho u)&=0,
&&\text{in }\Omega\times(0,T),\\
\varrho(\partial_tv+u\cdot\nabla v)-\Delta v+\partial_xp&=0,
&&\text{in }\Omega\times(0,T),\\
\partial_yp=0,\quad p&=\varrho,
&&\text{in }\Omega\times(0,T),\\
\partial_yv=w&=0,
&&\text{on }\partial\Omega\times(0,T),\\
\varrho(0)=\varrho_0,\quad v(0)&=v_0.
\end{aligned}
\right.
\end{equation}
This system is known as \emph{Compressible Primitive equations} in two space dimensions. One of its characteristic features is the absence of the vertical evolution equation. The vertical effect of the leading order in the limit $\eps \to 0$ is the pressure balance $\partial_y p=0$, which is also prominently known as the \emph{hydrostatic balance}. 
For this reason the limit is also often referred to as the hydrostatic limit of the Navier-Stokes equations, see, e.g. \cite{LiTiti2019,PaicuZhangZhang2020,liu}

To recover the vertical velocity, which is given diagnostically, we observe that
the pressure law $p=\varrho$ together with the hydrostatic balance implies that the density is independent of the vertical variable $y$, that is $\varrho = \varrho(t,x)$.
Therefore, integrating the continuity equation over the vertical interval and using the boundary conditions, gives
\[
\partial_t \varrho +\partial_x ( \varrho \overline v)=0,
\]
where $\overline v=\int_0^1v\,\d y$.
Subtracting this identity from the original continuity equation and integrating in vertical direction, we  obtain
\begin{equation}
    \label{eq:w} \varrho  w=-\int_0^y\partial_x( \varrho \widetilde v)(t,x,\eta)\d\eta,  \quad  \widetilde v=v-\overline v.
\end{equation}
In particular, the initial vertical velocity is determined by\begin{equation}\label{eq:w_0}
    w_0=-\frac1{ \varrho _0}\int_0^y
\partial_x( \varrho _0\widetilde v_0)(x,\eta)\d\eta,
\end{equation}
provided that \( \varrho _0\) is strictly positive. Note that for positive density, the reconstruction \eqref{eq:w} satisfies both boundary  conditions $w=0$ at $y=0,1$, since
\begin{equation*}
 (\varrho w)(t,x,0)=0 \ \text{ and } \
 (\varrho w)(t,x,1)=-\partial_x\left(\varrho\int_0^1\vtilde\,\d y\right)=0.
\end{equation*}
\subsection{Main Result} \mbox{} \\
\noindent
Before stating the main result, we specify the assumptions on the initial data in the following. Note that no smallness of the initial data is assumed.
\begin{asu}\label{asu:data}\mbox{}\\
 Assume
$ \varrho _0\in \rC^\infty(\mathbb T)$ with \(\inf_{x\in\mathbb T} \varrho _0(x)>0\) 
$, 
v_0\in \rC^\infty(\bar{\Omega})$ satisfying $\partial_y^{2j+1}v_0|_{\partial \Omega}=0$ for all integers $j\ge0$ and set $\varrho^\eps_0= \varrho_0$, $v^\eps_0 =v_0$ as well as $w^\eps_0 = w_0$, where $w_0$ is given by \eqref{eq:w_0}.
\end{asu}
\noindent 
The first result concerns global smooth well-posedness of \eqref{eq:CPE} for initial data satisfying the above assumptions and is stated as follows.
\begin{thm}[Smooth global well-posedness of \eqref{eq:CPE}]\label{prop:CPE-smooth}\mbox{}\\
Let $0<T<\infty$ and suppose the initial data satisfy \autoref{asu:data}.
Then \eqref{eq:CPE} admits a unique smooth solution
$(\varrho,v,w)\in\rC^\infty((0,T)\times\Omega)$, with
$\inf_{[0,T]\times\Omega}\varrho>0$. Moreover, for all nonnegative
integers $j,m$,
\begin{equation*}
\sup_{0\le t\le T}\bigl(
\|\partial_t^j\varrho(t)\|_{\rH^m}
+\|\partial_t^jv(t)\|_{\rH^m}
+\|\partial_t^jw(t)\|_{\rH^m}\bigr)<\infty.
\end{equation*}
\end{thm}
\noindent
Next, We remark that for every fixed $\eps\in(0,1]$ and initial data satisfying \autoref{asu:data}, the system \eqref{eq:epsCNS} admits a unique local,
smooth solution which we will denote throughout by $(\varrho^\eps, u^\eps)$.
This follows by adapting the classical local existence arguments
of Matsumura and Nishida \cite{Matsumura,Matsumura1983}.
% \begin{rem}
% The data extend smoothly to $\Omega=\T\times(\R/(2\Z))$,
% with $\varrho_0,v_0$ even and $w_0$ odd in $y$.
% Uniqueness preserves these symmetries. We perform the differentiated
% estimates on $\Omega$ and then restrict to $\Omega$; the corresponding
% Sobolev norms are equivalent up to fixed factors.
% \end{rem}

We are now in a position to formulate our main theorem, which concerns the rigorous global convergence of strong solutions of \eqref{eq:epsCNS} to strong solutions of \eqref{eq:CPE} for matched initial data, which is allowed to be large.
\begin{thm}[Hydrostatic limit of \eqref{eq:epsCNS}] \label{thm:limit2d}\mbox{}\\
Let $m \in \mathbb N_{\ge3}$ and $0<T<\infty$, and suppose the initial data satisfy \autoref{asu:data}.
Denote by $( \varrho ,v,w)$ the unique global strong solution of \eqref{eq:CPE}.
Then there exist $\eps_0>0$ and $C<\infty$,
depending only on $T$, $m$, and the initial data, such that, for every
$0<\eps\le\eps_0$, \eqref{eq:epsCNS} has a unique
strong solution $(\varrho^\eps, v^\eps, w^\eps)$ on $[0,T]$. Moreover it holds that
\begin{equation*}
\sup_{0\le t\le T}
\bigl(\| \varrho^\eps - \varrho 
\|_{\rH^{m+2}}+\|v^\eps - v \|_{\rH^{m+1}}
+\|w^\eps -w \|_{\rH^{m}}\bigr)+\bigg(\int_0^T\bigl(\|v^\eps-v\|_{\rH^{m+2}}^2+\|w^\eps-w\|_{\rH^{m+1}}^2\bigr)\,\d t\bigg)^{1/2}\le C\eps.
\end{equation*}
In addition, $\frac12 \varrho \le \varrho^\eps \le2 \varrho$.
\end{thm}
\noindent
The following result is an immediate consequence of the above result with.
\begin{cor}[Lifespan of solutions to \eqref{eq:epsCNS}]\mbox{}\\
Suppose that the initial data satisfy \autoref{asu:data}, and let
$T^\eps_{\max}$ denote the maximal existence time of the unique
strong solution to \eqref{eq:epsCNS}. Then
\begin{equation*}
\lim_{\eps\to0} T^\eps_{\max}=\infty.
\end{equation*}
In particular, for every $0<T<\infty$ there exists $\eps_T>0$,
depending only on $T$ and the initial data, such that the solution
exists on $[0,T]$ for every $0<\eps\le\eps_T$. No smallness
assumption on the initial data is required.
\end{cor}
\noindent
The next remark
concerns an improved convergence rate for the density.
\begin{rem}[Improved convergence density derivative]
Under the assumptions of \autoref{thm:limit2d}, we additionally have
\[
\sup_{0\le t\le T}
\|\partial_y(\varrho^\eps-\varrho)(t)\|_{\rH^{m}}
+
\bigg(
\int_0^T
\|\partial_y(\varrho^\eps-\varrho)\|_{\rH^{m+1}}^2\,\d t
\bigg)^{1/2}
\le C\eps^2,
\]
where $C>0$ depends only on $m$, $T$ and the initial data.
\end{rem}
\noindent
The proof of \autoref{thm:limit2d} relies on establishing estimates for the velocity errors $V$ and $W$ given by
\begin{equation*}
    V : = v^\eps -v \ \text{ and } \ W := w^\eps - w.
\end{equation*} This, in turn, relies on two main ingredients. The first being to establish global smooth solutions of \eqref{eq:CPE} for large initial data satisfying \autoref{asu:data}. This is done by extending our previous result \cite[Theorem 3.2]{MZ} by means of \emph{Angenent's parameter trick} \cite{AngenentSemiflows,AngenentCurves} which will be explained in \autoref{secregCPE}. 
The second ingredient is to establish global uniform estimates of the vertical velocity error $W$ independent of $\eps$. Indeed, a key difficulty is that the basic energy balance of \eqref{eq:epsCNS} controls the vertical velocity weighted by $\eps$. More precisely, set $\mathrm{e}(f)= f \log f - f +1$ then one obtains
\begin{equation*}
\begin{aligned}
\int_\Omega\varrho^\eps
 \bigl(|v^\eps|^2+\eps^2|w^\eps|^2\bigr)
 +2\mathrm{e}(\varrho^\eps)\d \Omega
 +2\int_0^t\|\nabla v^\eps\|_2^2
 +\eps^2\|\nabla w^\eps\|_2^2\d s=\int_\Omega\varrho_0
 \bigl(|v_0|^2+\eps^2|w_0|^2\bigr)
 +2\mathrm{e}(\varrho_0)\d \Omega
\end{aligned}
\end{equation*} 
for all $t>0$.
Contrary to using this balance alone, our approach relies on acoustic estimates for the logarithmic density difference. Specifically, we define $\ell$ by 
\begin{equation*}
    \ell := \log \left (\frac{\varrho^\eps}{\varrho} \right )
\end{equation*}
and note that $(\ell, U=( V,W))$ satisfies the system
\begin{equation}\label{eq:errors}
\left\{
\begin{aligned}
\partial_t \ell + u^\eps \cdot \nabla \ell
   +\nabla \cdot U
&=-V\partial_x (\log \varrho ), &&\text{in }\Omega\times(0,T),\\
\partial_t V+ u^\eps \cdot \nabla V
-\frac{\Delta V}{ \varrho^\eps}+\partial_x
\ell
&=\left(\frac1{ \varrho^\eps}-\frac1 \varrho \right)\Delta v
-U \cdot \nabla v,&&\text{in }\Omega\times(0,T),\\
\partial_t W+ u^\eps \cdot \nabla W
-\frac{\Delta W}{ \varrho^\eps}+\frac{\partial_y \ell}{\eps^2}+\partial_tw+u\cdot \nabla w-\frac{\Delta w}{ \varrho }
&=\left(\frac1{ \varrho^\eps}-\frac1 \varrho \right)\Delta w
- U \cdot \nabla w, &&\text{in }\Omega\times(0,T),\\
\partial_yV=W&=0,&&\text{on }\partial\Omega\times(0,T),
\end{aligned}
\right.
\end{equation}
with zero initial data.
We recover the unweighted vertical velocity error $W$ from the
logarithmic continuity equation in \eqref{eq:errors}. Using
$\partial_y\varrho=0$ and $w^\eps=w+W$, this equation reads
\[
W_y+W\,\partial_y(\log\varrho^\eps)
=-\partial_t\ell-v^\eps\partial_x\ell
-V\partial_x(\log\varrho)-w\partial_y\ell-\partial_xV.
\]
Thus, recovering $W$
without an $\eps$-weight requires an estimate for the time
derivative of the logarithmic density difference.
This approach follows the acoustic strategy of Liu and Titi
\cite{liu}, who reconstruct the vertical velocity from the
continuity equation and estimate the density through a damped
acoustic equation. Their velocity equations contain a
constant-coefficient Laplacian. In our setting, division of the
momentum equations by the density produces the variable
coefficient $(\varrho^\eps)^{-1}$. Consequently, the difference
equations and their differentiated forms contain additional
terms such as commutators $[\partial^\alpha,(\varrho^\eps)^{-1}]\Delta\ell$.

To this end, we derive the acoustic equation
\[
(\partial_t+u^\eps\cdot\nabla)
\left(\partial_t\ell-\frac{\Delta\ell}{\varrho^\eps}\right)
-\partial_{xx}\ell-\frac{\partial_{yy}\ell}{\eps^2}
=F,
\]
with a suitable right-hand side $F$. This equation is the
starting point of our estimates and will be derived in detail in \autoref{sec:acoustic2d}. \noindent
Motivated by this acoustic equation, for a fixed integer $m\ge3$ we introduce the energy
$\mathrm{E}_m(t)$ and the dissipation $\mathrm{D}_m(t)$ by
\begin{equation}\label{eq:ED}
\begin{aligned}
\mathrm{E}_m(t)
&=\|(\ell,V,\eps W)\|_{\rH^{m+1}}^2
+\|\partial_t\ell-\frac{\Delta\ell}{\varrho^\eps}\|_{\rH^{m}}^2
+\|\partial_t\ell\|_{\rH^{m}}^2
+2\|\partial_x\ell\|_{\rH^{m}}^2
+2\|\frac{\partial_y\ell}{\eps}\|_{\rH^{m}}^2,\\
\mathrm{D}_m(t)
&=\|\nabla(V,\eps W)\|_{\rH^{m+1}}^2
+\|\nabla\partial_t\ell\|_{\rH^{m}}^2
+\|\Delta\ell\|_{\rH^{m}}^2
+\|\frac{\nabla\partial_y\ell}{\eps}\|_{\rH^{m}}^2.
\end{aligned}
\end{equation}
The matched initial data and the logarithmic continuity equation
give $\ell(0)=V(0)=W(0)=\partial_t\ell(0)=0$, and hence
$\mathrm{E}_m(0)=0$.
We proceed under the bootstrap assumption
$\mathrm{E}_m(s)\le1$ on an interval where the strong solution $(\varrho^\eps, u^\eps)$ of \eqref{eq:epsCNS}
exists. Combining the acoustic estimates with the reconstruction
of $W$ and the higher-order momentum estimates, we obtain
\[
\mathrm{E}_m(t)+c_{T,m}\int_0^t\mathrm{D}_m(s)\,\d s
\le C_{T,m}\int_0^t\mathrm{E}_m(s)\,\d s+C_{T,m}\eps^2,
\]
with constants independent of $\eps$ and of the endpoint of
the bootstrap interval. Gronwall's inequality then bounds the
energy and the integrated dissipation by $C_{T,m}\eps^2$.
For sufficiently small $\eps$, this improves the bootstrap
bound to $\mathrm{E}_m\le\tfrac12$. A continuity and continuation
argument therefore extends the estimate to $[0,T]$, yielding
\[
\sup_{0\le t\le T}\mathrm{E}_m(t)
+\int_0^T\mathrm{D}_m(t)\,\d t
\le C_{T,m}\eps^2.
\]
Acoustic formulations are classical tools in the analysis of
singular limits of the compressible Navier-Stokes equations,
see, for instance, \cite{LionsMasmoudi1998} and the monograph
\cite{FeireislNovotny2009}.
They describe the fast temporal oscillations of the density
and the gradient component of the velocity.
In our setting, acoustic estimates provide control of
$\partial_t\ell$, which is essential for recovering the
vertical velocity error without an $\eps$-weight.

\section{Global smooth solution of the compressible primitive equations}
\label{secregCPE}
\noindent
This section is devoted to proving the first main theorem of this article, namely \autoref{prop:CPE-smooth}, which establishes 
smoothness of solutions of \eqref{eq:CPE} for initial data
satisfying \autoref{asu:data}. Our argument follows Angenent's parameter trick
\cite{AngenentSemiflows,AngenentCurves}. 
\begin{proof}[Proof of \autoref{prop:CPE-smooth}]
By \autoref{asu:data}, the initial data satisfy
\[
v_0\in\rX_\gamma\subset\rB^{2-2/p}_{q,p}(\Omega),
\quad
\varrho_0\in\rH^{1,q}(\T) \ \text{ and } \
\inf_{\T}\varrho_0>0,
\]
where
$\rX_\gamma=(\rL^q(\Omega),\rH^{2,q}_{\mathrm N}(\Omega))_{1-1/p,p}$
is the initial trace space and the subscript $\mathrm N$ denotes
homogeneous Neumann boundary conditions. The functor $(\cdot,\cdot)_{\theta,p}$ denotes the real interpolation functor for $\theta \in (0,1)$ and $p \in (1,\infty)$.
Consequently, \cite[Theorem~3.2]{MZ} yields a unique global strong
solution satisfying
\begin{equation*}
v\in\E_1(0,T):=\rH^{1,p}(0,T;\rL^q(\Omega))\cap\rL^p(0,T;\rH^{2,q}_{\mathrm N}(\Omega))
\ \text{ and } \
\varrho\in\rH^{1,p}(0,T;\rL^q(\T))\cap\rL^\infty(0,T;\rH^{1,q}(\T)),
\end{equation*}
for every $T>0$ and all finite $p,q\ge2$, with
$\inf_{[0,T]\times\T}\varrho>0$.

We apply Angenent's parameter trick
\cite{AngenentSemiflows,AngenentCurves}, following
\cite[Section~9.4]{PrussSimonett2016}.
For this purpose, we introduce hydrostatic Lagrangian coordinates
as in \cite{HIRZ:25} and \cite[Section~4]{MZ}.
For $a \in \T$, define the horizontal flow $\rX$ by
\[
\mathrm{X}(t,a)
=a+\int_0^t\overline v(s,\mathrm{X}(s,a))\,\d s
\]
and the Lagrangian unknowns by $\varrho^\rL$ and $v^\rL$ by
\[
\varrho^{\rL}(t,a)=\varrho(t,\mathrm{X}(t,a)) \ \text{ and } \ 
v^{\rL}(t,a,y)=v(t,\mathrm{X}(t,a),y).
\]
Denoting the Jacobian of the transformation
$(a,y)\mapsto(\mathrm{X}(t,a),y)$ by $\mathrm J$, that is,
\[
\mathrm{J}
:=\det D_{(a,y)}(\mathrm{X}(t,a),y)
=\partial_a\mathrm{X},
\]
we obtain $\partial_t(\varrho^{\rL}\mathrm{J})=0$ and therefore
\[
\varrho^{\rL}=\frac{\varrho_0}{\mathrm{J}}.
\]
In particular, $\varrho^\rL$ is fully determined by the initial data and the transformation.
We next encode the transformed equation and its initial value
in a nonlinear map.
Using \eqref{eq:w}, the transformed horizontal momentum equation
becomes
\[
\left\{
\begin{aligned}
\mathcal F(v^{\rL})&=0,
&&\text{in }\Omega\times(0,T),\\
\partial_yv^{\rL}&=0,
&&\text{on }\partial\Omega\times(0,T),\\
v^{\rL}(0)&=v_0,
&&\text{in }\Omega,
\end{aligned}
\right.
\]
where $\mathcal F$ is given by
\[
\begin{aligned}
\mathcal F(v^{\rL})
=\varrho^{\rL}
\bigg(
\partial_tv^{\rL}
+\frac{v^{\rL}-\overline v^\rL}{\mathrm{J}}
 \partial_av^{\rL}
-\frac{\partial_yv^{\rL}}{\varrho_0}
 \int_0^y
 \partial_a\bigl(
 \varrho^{\rL}\widetilde v^\rL
 \bigr)(t,a,z)\,\d z
\bigg)-\frac1{\mathrm{J}}
 \partial_a \left(\frac{\partial_av^{\rL}}{\mathrm{J}}\right)
-\partial_{yy}v^{\rL}
+\frac{\partial_a\varrho^{\rL}}{\mathrm{J}}.
\end{aligned}
\]
Here $\widetilde v^\rL=v^\rL-\overline v^\rL$.
The operator $\mathcal F$ depends only on $v^{\rL}$, since
$\mathrm{J}=\mathrm{J}[v^{\rL}]$ and
$\varrho^{\rL}=\varrho_0/\mathrm{J}[v^{\rL}]$.
We define the map $\mathrm S$ by
\[
\mathrm S:\mathcal U=\{z\in\E_1(0,T):
\inf_{[0,T]\times\T}\mathrm{J}[z]>0\}\subset\E_1(0,T)
\to\E_0(0,T)\times\rX_\gamma,
\quad
z\mapsto\bigl(\mathcal F(z),z(0)\bigr),
\]
so that $\mathrm S(v^{\rL})=(0,v_0)$. Choosing $p,q$ such that $2/p+2/q<1$, so that
\[
\E_1(0,T)\hookrightarrow
\rC([0,T];\rC^1(\overline\Omega)).
\]
This embedding controls the first derivatives of $z$,
while $\mathrm{J}[z]\in\rC([0,T];\rH^{1,q}(\T))$.
This implies that $ \mathrm S$ is smooth on $\mathcal U$.

We now proceed by proving interior regularity of $v^{\rL}$.
For this purpose, we fix $(t_0,a_0)\in(0,T)\times\T$ and
recall that regularity is a local property. It therefore
suffices to establish regularity of $v^{\rL}$ in
$(t_0-r,t_0+r)\times B_r(a_0)\times(0,1)$ for sufficiently
small $r>0$.
Choose $R>0$ such that $B_{3R}(a_0)$ lies in a coordinate
chart of $\T$, and let $\zeta$ be a smooth cut-off function
satisfying $\zeta(a)=1$ for $|a-a_0|<R$,
$\zeta(a)=0$ for $|a-a_0|>2R$, and $0\le\zeta(a)\le1$
elsewhere, with distances understood in this chart.
Choose also $\chi\in\rC_c^\infty(0,T)$ with $\chi=1$
near $t_0$. Define the truncated shift $\theta_{\lambda,\xi}$ by
\[
\theta_{\lambda,\xi}(t,a,y)
:=\bigl(t+\lambda\chi(t),\,a+\xi\zeta(a),\,y\bigr) \ \text{ for } \  (t,a,y)\in[0,T]\times\Omega.
\]
Then $\theta_{\lambda,\xi}$ is a diffeomorphism of
$[0,T]\times\Omega$ of class $\rC^\infty$, so that the map
\[
\theta:(-r,r)\times B_r(0)
\to\operatorname{Diff}^\infty([0,T]\times\Omega)
\]
is well-defined for sufficiently small $r>0$,
where $B_r(0)\subset\R$.

Next, set
$\E_0(0,T)=\rL^p(0,T;\rL^q(\Omega))$ and define the 
the pullback operator $\Theta$ by 
\[
\Theta_{\lambda,\xi} f =f\circ\theta_{\lambda,\xi} \ \text{ for }\ (\lambda,\xi)\in(-r,r)\times B_r(0)
\]
so that $\Theta_{\lambda,\xi}$ is an isomorphism on $\mathbb E_1(0,T)$ for sufficiently small $r>0$.
On pairs consisting of an equation and an initial value, we set
\[
\Theta_{\lambda,\xi}(f,h)
=\bigl(f\circ\theta_{\lambda,\xi},
       h(\cdot+\xi\zeta(\cdot),\cdot)\bigr).
\]
With this in mind, let $\mathcal V$ be an open neighborhood of
$(0,0,v^{\rL})$ in
$(-r,r)\times B_r(0)\times\mathbb E_1(0,T)$ such that
$\Theta_{\lambda,\xi}^{-1}z\in\mathcal U$
for every $(\lambda,\xi,z)\in\mathcal V$.
We define $\mathrm{H}$ by 
\[
\mathrm H:\mathcal V\to
\mathbb E_0(0,T)\times\rX_\gamma,
\quad
\mathrm H(\lambda,\xi,z)
:=\Theta_{\lambda,\xi}
\mathrm S(\Theta_{\lambda,\xi}^{-1}z)
=\bigl(
\Theta_{\lambda,\xi}
\mathcal F(\Theta_{\lambda,\xi}^{-1}z),z(0)
\bigr).
\]
One verifies using the chain rule, and the preceding mapping
properties that $\mathrm{H}$ is $\rC^\infty$ near
$(0,0,v^{\rL})$. Here we use the smoothness of $\varrho_0$.
Moreover, the smoothness of $v_0$ implies that
\[
\xi\mapsto v_0(\cdot+\xi\zeta(\cdot),\cdot)
\]
is smooth with values in $\rX_\gamma$.
Now, it holds that $ \mathrm H(0,0,v^{\rL})=(0,v_0)$, and we consider its Fr\'echet derivative $D_z \mathrm{H}$ evaluated at $v^\rL$, that is 
\[
D_z \mathrm H(0,0,v^{\rL})
=D \mathrm S(v^{\rL})
:\E_1(0,T)\to\E_0(0,T)\times\rX_\gamma.
\]
Then by the arguments in \cite[Section 5]{MZ}, $D_z \mathrm H(0,0,v^{\rL})$
is an isomorphism.
Freezing the principal coefficients on sufficiently short intervals makes the remaining terms a small perturbation for variations with zero initial trace, so maximal regularity and a Neumann-series argument yield local invertibility, which extends successively to $[0,T]$.

Applying the implicit function theorem
we obtain $\delta>0$ and
\[
\Phi\in\rC^\infty\bigl(
(-\delta,\delta)\times B_\delta(0);\E_1(0,T)
\bigr) \ \text{ with } \ \Phi(0,0)=v^{\rL} 
\]
such that
\[
\mathrm H(\lambda,\xi,\Phi(\lambda,\xi))
=\bigl(0,v_0(\cdot+\xi\zeta(\cdot),\cdot)\bigr)
.
\]
By local uniqueness in the implicit function theorem,
$\Phi(\lambda,\xi)=\Theta_{\lambda,\xi}v^{\rL}$.
Since the cutoffs equal one near $(t_0,a_0)$, the map
\[
(\lambda,\xi)\mapsto
v^{\rL}(t_0+\lambda,a_0+\xi,\cdot)
\]
is smooth. Hence $v^{\rL}$ has arbitrary time and horizontal
derivatives for positive times. Solving
$\mathcal F(v^{\rL})=0$ for $\partial_{yy}v^{\rL}$ and
differentiating this identity then gives all vertical
derivatives, proving interior regularity.

We next consider regularity at the vertical boundaries.
Since the transformations leave $y$ unchanged and preserve
the Neumann conditions, the time and horizontal derivative
estimates hold on the full vertical interval.
The even and odd reflection symmetries of the initial data
are preserved by uniqueness. Applying the same normal
regularity argument to the reflected equations therefore
gives smoothness up to $y=0,1$ for positive times.

FInally, to include the initial time, we use the spatial-parameter
argument on $[0,T]$, with the smooth transformed initial data
$v_0(\cdot+\xi\zeta(\cdot),\cdot)$.
Higher time derivatives follow inductively from the
differentiated equations and maximal regularity, with initial
values determined by the equations.
The smooth reflected initial data provide the Neumann
compatibility conditions at every order.
Thus $v^{\rL}$, $\mathrm{J}$, and
$\varrho^{\rL}=\varrho_0/\mathrm{J}$ are smooth up to
$t=0$ and the boundaries.
Regularity at $t=T$ follows by applying the positive-time
argument on $[0,T']$ with $T'>T$, which is possible by global
strong existence.
Returning to Eulerian coordinates and recovering $w$ from
\eqref{eq:w} proves the asserted bounds.
\end{proof}

\section{Acoustic estimates}\label{sec:acoustic2d}
\noindent
This section is devoted to deriving the acoustic damped wave type equation for the logarithmic density difference $\ell$ given by 
\begin{equation*}
    \ell = \log \left ( \frac{\varrho^\eps}{\varrho} \right )
\end{equation*}
and establishing estimates for $\ell$ under the bootstrap condition $\mathrm{E}_m\le1$.

We derive the acoustic equation from the difference
system \eqref{eq:errors}. 
Since $\partial_y\log\varrho=0$, the logarithmic continuity
equation reads
\begin{equation*}
\partial_t\ell+u^\eps\cdot\nabla\ell+\operatorname{div}U
=-U\cdot\nabla\log\varrho.
\end{equation*}
Differentiating this equation in time gives
\begin{equation*}
(\partial_t+u^\eps\cdot\nabla)\partial_t\ell
=-\partial_tu^\eps\cdot\nabla\ell
-\operatorname{div}\partial_tU
-\partial_t(U\cdot\nabla\log\varrho).
\end{equation*}
Here we replace $\div \dt U$ by 
applying the divergence to the momentum equations in
\eqref{eq:errors}, to obtain
\begin{equation*}
\begin{aligned}
\operatorname{div}\partial_tU
={}&-\operatorname{div}
\bigl(u^\eps\cdot\nabla U+U\cdot\nabla u\bigr)
+\nabla\bigl((\varrho^\eps)^{-1}\bigr)\cdot\Delta U
+\frac{\Delta\operatorname{div}U}{\varrho^\eps}
-\partial_{xx}\ell-\frac{\partial_{yy}\ell}{\eps^2}\\
&+\operatorname{div}\left(
\bigl((\varrho^\eps)^{-1}-\varrho^{-1}\bigr)\Delta u
\right)
-\partial_y\left(
\partial_tw+u\cdot\nabla w-\frac{\Delta w}{\varrho}
\right).
\end{aligned}
\end{equation*}
To further express $\Delta \div U$ in terms of the density we use
the logarithmic continuity equation
\begin{equation*}
\operatorname{div}U
=-(\partial_t+u^\eps\cdot\nabla)\ell
-U\cdot\nabla\log\varrho,
\end{equation*}
and calculate
\begin{equation*}
-\frac{\Delta\operatorname{div}U}{\varrho^\eps}
=
\frac1{\varrho^\eps}
(\partial_t+u^\eps\cdot\nabla)\Delta\ell
+\frac{[\Delta,u^\eps\cdot\nabla]\ell}{\varrho^\eps}
+\frac{\Delta(U\cdot\nabla\log\varrho)}{\varrho^\eps}.
\end{equation*}
Here $[A,B]f=A(Bf)-B(Af)$ denotes the commutator, and
\begin{equation*}
[\Delta,u^\eps\cdot\nabla]\ell
=\Delta u^\eps\cdot\nabla\ell
+2\nabla u^\eps:\nabla^2\ell,
\end{equation*}
where $A:B=\sum_{i,j}A_{ij}B_{ij}$ denotes the matrix
contraction.
Moreover, the product rule gives
\begin{equation*}
(\partial_t+u^\eps\cdot\nabla)
\left(\frac{\Delta\ell}{\varrho^\eps}\right)
=
\left[(\partial_t+u^\eps\cdot\nabla)(\varrho^\eps)^{-1}\right]
\Delta\ell
+\frac1{\varrho^\eps}
(\partial_t+u^\eps\cdot\nabla)\Delta\ell.
\end{equation*}
Combining these identities yields the following the acoustic equation
for the logarithmic density error
\begin{equation}\label{eq:acoustic}
(\partial_t+u^\eps\cdot\nabla)
\left(\partial_t\ell-\frac{\Delta\ell}{\varrho^\eps}\right)
-\partial_{xx}\ell-\frac{\partial_{yy}\ell}{\eps^2}
=F,
\end{equation}
where the right hand side $F$ is given by
\begin{equation}\label{eq:Q}
\begin{aligned}
F=&-\partial_tu^\eps\cdot\nabla\ell
-\partial_t(U\cdot\nabla\log\varrho)
+\operatorname{div}
\bigl(u^\eps\cdot\nabla U+U\cdot\nabla u\bigr)-\nabla\bigl((\varrho^\eps)^{-1}\bigr)\cdot\Delta U
\\&-\operatorname{div}\left( \left(
\frac{1}{\varrho^\eps}- \frac{1}{\varrho}\right )\Delta u
\right)+\frac1{\varrho^\eps}
\left(
\Delta u^\eps\cdot\nabla\ell
+2\nabla u^\eps:\nabla^2\ell
+\Delta(U\cdot\nabla\log\varrho)
\right)\\&-\left[
(\partial_t+u^\eps\cdot\nabla)(\varrho^\eps)^{-1}
\right]\Delta\ell
+\partial_y\left(
\partial_tw+u\cdot\nabla w-\frac{\Delta w}{\varrho}
\right).
\end{aligned}
\end{equation}
Let us now specify the bootstrap condition. Recall the energy $\mathrm{E}_m$ and the dissipation $\mathrm{D}_m$ defined in \eqref{eq:ED}. Since $\mathrm{E}_m$ is continuous in time with $\mathrm{E}_m(0)=0$ and the solution $(\varrho^\eps, u^\eps)$ of \eqref{eq:epsCNS} exists locally in time, we obtain the following condition.
\begin{cor}[Bootstrap condition]\label{corboot} \mbox{} \\ 
Let $0<T<\infty$. There exists a time interval $[0,\tau] \subset [0,T]$ such that $\mathrm{E}_m(s) \leq 1$ for all $s \in [0,\tau]$.
\end{cor}
\noindent
For all subsequent higher-order integrations by parts, we implicitly work
on the doubled periodic domain
$\T\times(\R/(2\Z))$.
The compatibility conditions in \autoref{asu:data} give smooth
even extensions of $\varrho_0,v_0$ and an odd extension of $w_0$.
Uniqueness preserves these symmetries, that is $\varrho^\eps$, $\varrho$,
$\ell$, $v^\eps$, $v$, and $V$ are even in $y$, while $w^\eps$,
$w$, and $W$ are odd. We use the same notation for the extensions.
Their Sobolev norms are equivalent to those on $\Omega$ up to
fixed factors, and integration by parts has no
boundary terms.

Throughout the estimates, $C>0$ denotes a generic constant
depending only on $T$, $m$, and the initial data, unless an
additional dependence is explicitly stated. It may change from
line to line and is independent of $\eps$ and of the endpoint
$\tau$ of the bootstrap interval. Constants resulting from
Young's inequality may also depend on its auxiliary parameter.
We will frequently use the following
 product and commutator bounds
\begin{align*}
 \norm{fg}_{\rH^k}&\le C(\norm f_\infty\norm g_{\rH^k}
                       +\norm f_{\rH^k}\norm g_\infty),\\
 \norm{[\partial^\alpha,f]g}_2
 &\le C(\norm{\nabla f}_\infty\norm g_{\rH^{k-1}}
                       +\norm f_{\rH^k}\norm g_\infty),\quad 1\le|\alpha|\le k,
\end{align*}
which follow from
Leibniz' rule and that
$\rH^{m-1}$, $\rH^{m}$, and $\rH^{m+1}$ are algebras, and
$\rH^{m}\hookrightarrow \rW^{1,\infty}$ and $\rH^{m+1}\hookrightarrow \rW^{2,\infty}$ in two dimensions.
An immediate consequence of \autoref{corboot} and
$\varrho^\eps=\varrho e^\ell$ is that $\varrho^\eps, (\varrho^\eps)^{-1} \in \rH^{m+1}$ with 
\begin{equation*}
    \| \varrho^\eps \|_{\rH^{m+1}} + \| (\varrho^\eps)^{-1} \|_{\rH^{m+1}} \leq C 
\end{equation*}
where $C>0$ only depends on $T$, $m$ and the initial data. We conclude the following bounds on the vertical difference $W$.
\begin{prop}[$W, W_y \in \rH^m$]
\label{prop:Wlow}\mbox{}\\
Suppose that the bootstrap condition in \autoref{corboot}
holds. Then
\begin{equation*}
\|W\|_{\rH^m}+\|W_y\|_{\rH^m}
\le C\mathrm{E}_m^{1/2},
\end{equation*}
where $C>0$ depends only on $T$, $m$ and the initial data.
\end{prop}

\begin{proof}
Using $w^\eps=w+W$ and
$\partial_y\log\varrho^\eps=\partial_y\ell$, the logarithmic
continuity equation in \eqref{eq:errors} gives
\begin{equation}\label{eq:Wy}
W_y+(\partial_y\log\varrho^\eps)W
=-\partial_t\ell-v^\eps\partial_x\ell
-V\partial_x\log\varrho-w\partial_y\ell-\partial_xV.
\end{equation}
Multiplication by $\varrho^\eps$ and integration from $y=0$,
where $W=0$, reconstruct $W$. Since $v^\eps=v+V$ is bounded
in $\rH^{m+1}$, the coefficient bounds and Sobolev product
estimates yield
\begin{equation*}
\begin{aligned}
\|W\|_{\rH^m}+\|W_y\|_{\rH^m}
&\le C\bigl(
\|\partial_t\ell\|_{\rH^m}
+\|\ell\|_{\rH^{m+1}}
+\|V\|_{\rH^{m+1}}
\bigr)
\le C\mathrm{E}_m^{1/2}.
\end{aligned}
\end{equation*}
In particular, $u^\eps=u+(V,W)$ and
$\operatorname{div}u^\eps=\operatorname{div}u+\partial_xV+W_y$,
so Sobolev embedding also gives
\begin{equation}\label{eqaux2}
\|u^\eps\|_{\rH^m}
+\|\operatorname{div}u^\eps\|_{\rH^m}
+\|\nabla u^\eps\|_{\rL^\infty}
+\|\operatorname{div}u^\eps\|_{\rL^\infty}\le C.
\end{equation}
\end{proof}
\noindent
We next recover two spatial derivatives of the logarithmic density error.

\begin{prop}[$\ell \in \rH^{m+2}$]
\label{prop:elliptic}\mbox{}\\
Suppose that the bootstrap condition in \autoref{corboot}
holds. Then
\begin{equation*}
\|\ell\|_{\rH^{m+2}}\le C\mathrm{E}_m^{1/2},
\end{equation*}
where $C>0$ depends only on $T$, $m$ and the initial data.
\end{prop}

\begin{proof}
The identity
\begin{equation*}
\Delta\ell
=\varrho^\eps\left[
\partial_t\ell-
\left(\partial_t\ell-\frac{\Delta\ell}{\varrho^\eps}\right)
\right]
\end{equation*}
and the algebra property of $\rH^m$ imply
\begin{equation*}
\|\Delta\ell\|_{\rH^m}
\le C\big(
\|\partial_t\ell\|_{\rH^m}
+\|\partial_t\ell-\frac{\Delta\ell}{\varrho^\eps}
\|_{\rH^m}
\big)
\le C\mathrm{E}_m^{1/2}.
\end{equation*}
Hence, it follows that
\begin{equation*}
\|\ell\|_{\rH^{m+2}}
\le C\bigl(\|\Delta\ell\|_{\rH^m}+\|\ell\|_{\rL^2}\bigr)
\le C\mathrm{E}_m^{1/2}.\qedhere
\end{equation*} 
\end{proof}
\noindent
We record the coefficient bounds used below. By
\autoref{prop:elliptic}, the identity
$\varrho^\eps=\varrho e^\ell$, and the composition estimates,
$\varrho^\eps$ and its reciprocal are uniformly bounded in
$\rH^{m+2}$. Moreover,
\begin{equation*}
\frac1{\varrho^\eps}-\frac1\varrho
=\frac{e^{-\ell}-1}{\varrho},
\quad
\partial_y\log\varrho^\eps=\ell_y \ \text{ and } \
\partial_y\left(\frac1{\varrho^\eps}\right)
=-\frac{\ell_y}{\varrho^\eps}.
\end{equation*}
The product estimate, \eqref{eq:ED}, and Sobolev embedding
therefore yield
\begin{equation}\label{eqaux1}
\begin{aligned}
\frac1C\le\varrho^\eps\le C,
\quad
\|\varrho^\eps\|_{\rH^{m+2}}
+\|\frac1{\varrho^\eps}\|_{\rH^{m+2}}&\le C,\quad \|\frac1{\varrho^\eps}-\frac1\varrho\|_{\rH^{m+2}}
+\|\frac{\ell_y}{\eps}\|_{\rH^m}
+\|\frac{\partial_y(\varrho^\eps)^{-1}}{\eps}\|_{\rH^m}
\le C\mathrm{E}_m^{1/2} \ \text{ and } \\
\|\nabla(\varrho^\eps)^{-1}\|_{\rL^\infty}
+\|\frac{\partial_y(\varrho^\eps)^{-1}}{\eps}\|_{\rL^\infty}
&\le C.
\end{aligned}
\end{equation}

\noindent
It follows that we can upgrade the vertical estimates to obtain the following.

\begin{prop}[$W,W_y\in\rH^{m+1}$]
\label{prop:Whigh}\mbox{}\\
Suppose that the bootstrap condition in \autoref{corboot}
holds. Then
\begin{equation*}
\|W\|_{\rH^{m+1}}+\|W_y\|_{\rH^{m+1}}
\le C\bigl(\mathrm{E}_m^{1/2}+\mathrm{D}_m^{1/2}\bigr),
\end{equation*}
where $C>0$ depends only on $T$, $m$, and the initial data.
\end{prop}

\begin{proof}
Applying the reconstruction argument in \eqref{eq:Wy} at
order $m+1$, and using \autoref{prop:elliptic}, gives
\begin{equation*}
\begin{aligned}
\|W\|_{\rH^{m+1}}+\|W_y\|_{\rH^{m+1}}
\le C\bigl(
\|\partial_t\ell\|_{\rH^{m+1}}
+\|\ell\|_{\rH^{m+2}}
+\|V\|_{\rH^{m+2}}\bigr)\le C\bigl(\mathrm{E}_m^{1/2}+\mathrm{D}_m^{1/2}\bigr),
\end{aligned}
\end{equation*}
where the last inequality follows from \eqref{eq:ED}.
\end{proof}
\noindent
We next estimate the velocity time derivatives. For the
residual in the vertical momentum equation, set
\begin{equation*}
G=\partial_tw+u\cdot\nabla w-\varrho^{-1}\Delta w.
\end{equation*}
The regularity of the \eqref{eq:CPE} solution in \autoref{prop:CPE-smooth}
gives the bound
\begin{equation}\label{eq:G-bounds}
\sup_{0\le s\le T}
\bigl(\|G(s)\|_{\rH^{m+1}}
+\|\partial_tG(s)\|_{\rH^m}\bigr)\le C,
\end{equation}
where $C$ depends only on $T$, $m$, and the initial data.
\begin{prop}[Velocity time derivatives]
\label{prop:ut}\mbox{}\\
Suppose that the bootstrap condition in \autoref{corboot}
holds. Then
\begin{equation*}
\|\partial_tV\|_{\rH^m}+\|\eps\partial_tW\|_{\rH^m}
\le C\bigl(\mathrm{E}_m^{1/2}+\mathrm{D}_m^{1/2}+\eps\bigr),
\end{equation*}
where $C>0$ depends only on $T$, $m$, and the initial data.
\end{prop}

\begin{proof}
We use the horizontal momentum equation in \eqref{eq:errors}
and multiply the vertical momentum equation by $\eps$.
Using \eqref{eqaux1}, \eqref{eqaux2}, \eqref{eq:G-bounds},
and the product estimate yields
\begin{equation*}
\begin{aligned}
\|\partial_tV\|_{\rH^m}+\|\eps\partial_tW\|_{\rH^m}
&\le C\bigl(
\|(V,\eps W)\|_{\rH^{m+2}}
+\|\nabla\ell\|_{\rH^m}
+\|\frac{\ell_y}{\eps}\|_{\rH^m}+\|U\|_{\rH^m}
+\|\frac{1}{\varrho^\eps} - \frac{1}{\varrho}\|_{\rH^m}
+\eps\bigr)
\\&\le C\bigl(\mathrm{E}_m^{1/2}+\mathrm{D}_m^{1/2}+\eps\bigr).
\end{aligned}
\end{equation*}
Here the final $\eps$ comes from the source $\eps G$;
the last inequality follows from \eqref{eqaux1},
\autoref{prop:Wlow}, and \eqref{eq:ED}.
\end{proof}

\noindent
We next estimate the source $F$ in \eqref{eq:Q}.
Its term $\partial_yG$ is treated in the acoustic energy
estimates below; we first bound the remaining terms.
\begin{lem}[Estimate for $F$]\label{lem:Q}\mbox{}\\
Suppose that the bootstrap condition in \autoref{corboot} holds.
Then the source term in \eqref{eq:Q} satisfies
\begin{equation*}
\|F-\partial_y G\|_{\rH^m}
\le C\bigl(\mathrm{E}_m^{1/2}+\mathrm{D}_m^{1/2}+\eps\bigr),
\end{equation*}
where $C>0$ depends only on $T$, $m$ and the initial data.
\end{lem}

\begin{proof}
Since $\partial_y\log\varrho=0$, the two time-derivative terms
in \eqref{eq:Q} satisfy
\begin{equation*}
\begin{aligned}
\partial_tu^\eps\cdot\nabla\ell
+\partial_t(U\cdot\nabla\log\varrho)=\partial_tV\,\partial_x\log\varrho^\eps
+(\eps\partial_tW)\frac{\ell_y}{\eps}
+\partial_tu\cdot\nabla\ell
+V\partial_t\partial_x\log\varrho.
\end{aligned}
\end{equation*}
By
\autoref{prop:ut}, \autoref{prop:elliptic}, \eqref{eqaux1},
and the CPE bounds in \autoref{prop:CPE-smooth}, we find that
\begin{equation*}
\begin{aligned}
\|
\partial_tu^\eps\cdot\nabla\ell
+\partial_t(U\cdot\nabla\log\varrho)
\|_{\rH^m}
&\le C\bigl(
\|\partial_tV\|_{\rH^m}
+\|\eps\partial_tW\|_{\rH^m}
 \|\frac{\ell_y}{\eps}\|_{\rH^m}
+\|\ell\|_{\rH^{m+1}}
+\|V\|_{\rH^m}
\bigr)\\
&\le C\bigl(
\mathrm{E}_m^{1/2}+\mathrm{D}_m^{1/2}+\eps
\bigr).
\end{aligned}
\end{equation*}
Expanding the convection terms gives
\begin{equation*}
\begin{aligned}
\operatorname{div}(u^\eps\cdot\nabla U+U\cdot\nabla u)&
=V_x(v_x^\eps+v_x)+2v_y^\eps W_x+2V_yw_x
+W_y(w_y^\eps+w_y)+v^\eps(V_{xx}+W_{xy})\\&\quad+V(v_{xx}+w_{xy})+w^\eps(V_{xy}+W_{yy})+W(v_{xy}+w_{yy}).
\end{aligned}
\end{equation*}
Thus \autoref{prop:Wlow}, \autoref{prop:Whigh} and the energy
definitions yield
\begin{equation*}
\begin{aligned}
\|\operatorname{div}(u^\eps\cdot\nabla U+U\cdot\nabla u)\|_{\rH^m}
\le C\bigl(\|U\|_{\rH^{m+1}}
+\|V_x+W_y\|_{\rH^{m+1}}\bigr)\le C\bigl(\mathrm{E}_m^{1/2}+\mathrm{D}_m^{1/2}\bigr).
\end{aligned}
\end{equation*}
For the viscosity-gradient and Laplacian-commutator terms, use
\begin{equation*}
\ell_y\Delta W=\frac{\ell_y}{\eps}\Delta(\eps W) \ \text{ and } \ 
\partial_y(\varrho^\eps)^{-1}\Delta W
=\frac{\partial_y(\varrho^\eps)^{-1}}{\eps}\Delta(\eps W).
\end{equation*}
The product estimate, \eqref{eqaux1}, \eqref{eqaux2},
\autoref{prop:elliptic}, and \autoref{prop:Whigh} give
\begin{equation*}
\begin{aligned}
&\quad\|\nabla(\varrho^\eps)^{-1}\cdot\Delta U\|_{\rH^m}
+\|\frac{\Delta u^\eps\cdot\nabla\ell
+2\nabla u^\eps:\nabla^2\ell}{\varrho^\eps}\|_{\rH^m}
\\&\le C\Bigl[\|V\|_{\rH^{m+2}}
+\|\Delta(\eps W)\|_{\rH^m}
\left(\|\frac{\ell_y}{\eps}\|_{\rH^m}
+\|\frac{\partial_y(\varrho^\eps)^{-1}}{\eps}\|_{\rH^m}\right)+(1+\|U\|_{\rH^{m+1}})\|\ell\|_{\rH^{m+2}}\Bigr]\\
&\le C\bigl(\mathrm{E}_m^{1/2}+\mathrm{D}_m^{1/2}\bigr).
\end{aligned}
\end{equation*}
Finally, $U\cdot\nabla\log\varrho=V\partial_x\log\varrho$ and
the logarithmic continuity equation gives
\begin{equation}\label{eq:inverse-continuity}
(\partial_t+u^\eps\cdot\nabla)(\varrho^\eps)^{-1}
=(\varrho^\eps)^{-1}\operatorname{div}u^\eps.
\end{equation}
Using \eqref{eqaux1} and \eqref{eqaux2}, the remaining terms obey
\begin{equation*}
\begin{aligned}
&\quad\|\operatorname{div}\left(
\bigl((\varrho^\eps)^{-1}-\varrho^{-1}\bigr)\Delta u
\right)\|_{\rH^m}
+\|\frac{\Delta(U\cdot\nabla\log\varrho)}{\varrho^\eps}\|_{\rH^m}+\|\left[(\partial_t+u^\eps\cdot\nabla)
(\varrho^\eps)^{-1}\right]\Delta\ell\|_{\rH^m}\\
&\le C\Bigl(
\|(\varrho^\eps)^{-1}-\varrho^{-1}\|_{\rH^{m+1}}
+\|V\|_{\rH^{m+2}}+\|\ell\|_{\rH^{m+2}}\Bigr)\\
&\le C\bigl(\mathrm{E}_m^{1/2}+\mathrm{D}_m^{1/2}\bigr).
\end{aligned}
\end{equation*}
Combining these bounds proves the assertion.
\end{proof}
\noindent
The previously established estimates now allow us to consider the full acoustic equation \eqref{eq:acoustic} and establish its energy bounds up to derivatives of the non small term $\partial_y G$. This is collected in the following.
\begin{lem}[$\partial_t\ell-(\varrho^\eps)^{-1}\Delta\ell$ estimate]
\label{lem:acoustic-energy}\mbox{}\\
Suppose that the bootstrap condition in \autoref{corboot} holds.
For every $\delta>0$, one has
\begin{equation*}
\begin{aligned}
&\quad\frac{\d}{\d t}\Biggl(
 \|\partial_t\ell-\frac{\Delta\ell}{\varrho^\eps}\|_{\rH^m}^2
 +\|\partial_x\ell\|_{\rH^m}^2
 +\|\frac{\ell_y}{\eps}\|_{\rH^m}^2
 +2\sum_{|\alpha|\le m}\int_{\Omega}
 \partial^\alpha G \,
 \partial^\alpha\ell_y\Biggr)+\frac1C\left(
 \|\Delta\ell\|_{\rH^m}^2
 +\|\frac{\nabla\ell_y}{\eps}\|_{\rH^m}^2\right)
 \\&\le\delta\mathrm{D}_m+C_\delta(\mathrm{E}_m+\eps^2),
\end{aligned}
\end{equation*}
where $C>0$ depends only on $T$, $m$
and the initial data while $C_\delta >0$ depends additionally on $\delta$.
\end{lem}

\begin{proof}
For $|\alpha|\le m$, applying $\partial^\alpha$ to \eqref{eq:acoustic} yields 
\begin{equation*}
\begin{aligned}
\partial_t\partial^\alpha (\partial_t \ell-\frac{\Delta \ell}{ \varrho^\eps })+u^\eps\cdot\nabla\partial^\alpha (\partial_t \ell-\frac{\Delta \ell}{ \varrho^\eps })
 -\partial^\alpha\bigl(\partial_{xx}\ell+\eps^{-2}\ell_{yy}\bigr)
&=\partial^\alpha F-[\partial^\alpha,u^\eps\cdot\nabla](\partial_t\ell-\frac{\Delta \ell}{ \varrho^\eps }).
\end{aligned}
\end{equation*}
Multiplying by $\partial^\alpha (\partial_t\ell-\frac{\Delta \ell}{ \varrho^\eps })$
and integrating in space, we obtain
\begin{equation}\label{eq:acoustic-tested}
\begin{aligned}
&\quad\frac{1}2\frac{\d}{\d t}\|\partial^\alpha (\partial_t\ell-\frac{\Delta \ell}{ \varrho^\eps })\|_{\rL^2}^2
-\int_{\Omega}\partial^\alpha
  \bigl(\partial_{xx}\ell+\eps^{-2}\ell_{yy}\bigr)
  \partial^\alpha(\partial_t\ell-\frac{\Delta \ell}{ \varrho^\eps })\\
&=\frac{1}2\int_{ \Omega}
    (\operatorname{div}u^\eps)|\partial^\alpha (\partial_t\ell-\frac{\Delta \ell}{ \varrho^\eps })|^2
  -\int_{\Omega}[\partial^\alpha,u^\eps\cdot\nabla](\partial_t\ell-\frac{\Delta \ell}{ \varrho^\eps })
      \,\partial^\alpha (\partial_t\ell-\frac{\Delta \ell}{ \varrho^\eps })
 +\int_{\Omega}\partial^\alpha F\,\partial^\alpha (\partial_t\ell-\frac{\Delta \ell}{ \varrho^\eps }).
\end{aligned}
\end{equation}
We decompose the pressure term on the left-hand side of \eqref{eq:acoustic-tested} as follows
\begin{equation*}\begin{aligned}
   - \int_{\Omega}\partial^\alpha
  \bigl(\partial_{xx}\ell+\eps^{-2}\ell_{yy}\bigr)
  \partial^\alpha(\partial_t\ell-\frac{\Delta \ell}{ \varrho^\eps })&= -\int_{\Omega}\partial^\alpha
 \bigl(\partial_{xx} \ell+\eps^{-2}\ell_{yy}\bigr)
 \partial_t\partial^\alpha \ell+\int_{\Omega}\frac{\Delta\partial^\alpha \ell}{ \varrho^\eps}
    \,\partial^\alpha\bigl(\partial_{xx}\ell+\eps^{-2}\ell_{yy}\bigr)\\&\quad+\int_{\Omega}\partial^\alpha
    \bigl(\partial_{xx}\ell+\eps^{-2}\ell_{yy}\bigr)
    [\partial^\alpha,( \varrho^\eps)^{-1}]\Delta \ell
\end{aligned}
\end{equation*}
For the first term, integration by parts gives
\begin{equation*}
    \begin{aligned}
&-\int_{\Omega}\partial^\alpha
 \bigl(\partial_{xx} \ell+\eps^{-2}\ell_{yy}\bigr)
 \partial_t\partial^\alpha \ell=\frac{1}2\frac{d}{dt}
 \left(\|\partial_{x}\partial^\alpha \ell\|_{\rL^2}^2
        +\|\frac{\partial^\alpha \ell_y}{\eps}\|_{\rL^2}^2\right).
\end{aligned}
\end{equation*}
For the second term, expanding the Laplacian and integrating the mixed term by parts yields
\begin{equation*}
\begin{aligned}
\int_{\Omega}\frac1{ \varrho^\eps}
  \Delta\partial^\alpha\ell\,
  \partial^\alpha(\ell_{xx}+\eps^{-2}\ell_{yy})
&=\int_{\Omega}\frac1{ \varrho^\eps}
  \left(
     |\partial_{xx}\partial^\alpha\ell|^2
    +(1+\eps^{-2})|\partial_{xy}\partial^\alpha\ell|^2
    +\eps^{-2}|\partial_{yy}\partial^\alpha\ell|^2
  \right)\\
&\quad+(1+\eps^{-2})\int_{\Omega}
  \left[
    \partial_x \left(\frac1{ \varrho^\eps}\right)
      \partial_{xy}\partial^\alpha\ell
   -\partial_y \left(\frac1{ \varrho^\eps}\right)
      \partial_{xx}\partial^\alpha\ell
  \right]\partial_y\partial^\alpha\ell .
\end{aligned}
\end{equation*}
By \eqref{eqaux1}, the coefficient is uniformly positive
and its horizontal and weighted vertical derivatives are
bounded. After summing over \(|\alpha|\le m\), the positive terms are bounded below by
\begin{equation*}
\frac1C\left(
   (1+\eps^{-2})\|\ell_{xy}\|_{\rH^{m}}^2
+\|\ell_{xx}\|_{\rH^{m}}^2+\eps^{-2}\|\ell_{yy}\|_{\rH^{m}}^2
\right)
\ge \frac{1}{2C}(
\|\Delta\ell\|_{\rH^{m}}^2
+\|\frac{\nabla\ell_y}{\eps}\|_{\rH^{m}}^2),
\end{equation*}
where we use \(
\|\Delta\ell\|_{\rH^{m}}^2
=\|\ell_{xx}\|_{\rH^{m}}^2+2\|\ell_{xy}\|_{\rH^{m}}^2+\|\ell_{yy}\|_{\rH^{m}}^2
\) and the inequalities \(2+\eps^{-2}\le 2(1+\eps^{-2})\) and \(1+\eps^{-2}\le 2\eps^{-2}\).
Using \eqref{eqaux1}, Cauchy-Schwarz and Young's
inequalities give
\begin{equation*}
\begin{aligned}
(1+\eps^{-2})
\big|\sum_{|\alpha|\le m}\int_{\Omega}
 \partial_x \left(\frac1{ \varrho^\eps}\right)
 \partial^\alpha\ell_{xy}\,\partial^\alpha\ell_y\big|&\le C(1+\eps^{-2})
 \|\ell_{xy}\|_{\rH^{m}}\|\ell_y\|_{\rH^{m}}
\\&\le 2C
\|\frac{\ell_{xy}}{\eps}\|_{\rH^{m}}
 \|\frac{\ell_y}{\eps}\|_{\rH^{m}}\le 
\frac{1}{4C}\|\frac{\nabla\ell_y}{\eps}\|_{\rH^{m}}^2
+C\|\frac{\ell_y}{\eps}\|_{\rH^{m}}^2.
\end{aligned}
\end{equation*}
Similarly, the weighted vertical coefficient bound in
\eqref{eqaux1} yields
\begin{equation*}
\begin{aligned}
(1+\eps^{-2})
\big|\sum_{|\alpha|\le m}\int_{\Omega}
\partial_y \left(\frac1{ \varrho^\eps}\right)
\partial^\alpha\ell_{xx}\,\partial^\alpha\ell_y\big|
&\le C(1+\eps^{-2})\eps
\|\ell_{xx}\|_{\rH^{m}}\|\ell_y\|_{\rH^{m}}
\\&\le 2C\|\ell_{xx}\|_{\rH^{m}}
 \|\frac{\ell_y}{\eps}\|_{\rH^{m}}\le
\frac{1}{4C}
\|\Delta\ell\|_{\rH^{m}}^2
+C\|\frac{\ell_y}{\eps}\|_{\rH^{m}}^2.
\end{aligned}
\end{equation*}
Combining these estimates with \eqref{eqaux1}, we obtain
\begin{equation*}
\begin{aligned}
&\sum_{|\alpha|\le m}\int_{\Omega}
 \frac{1}{ \varrho^\eps}\,
 \Delta\partial^\alpha\ell\,
 \partial^\alpha \left(\ell_{xx}+\eps^{-2}\ell_{yy}\right)\ge
 \frac1C\left(
   \|\Delta\ell\|_{\rH^{m}}^2
   +\|\frac{\nabla\ell_y}{\eps}\|_{\rH^{m}}^2
 \right)-C \mathrm{E}_m .
\end{aligned}
\end{equation*}
For the coefficient commutator, integration by parts gives
\begin{equation}\label{eq:acoustic-coefficient-commutator}
\begin{aligned}
&\int_{\Omega}
 \partial^\alpha \left(\ell_{xx}+\eps^{-2}\ell_{yy}\right)
 [\partial^\alpha,( \varrho^\eps)^{-1}]\Delta\ell=-
 \int_{\Omega}
 (\partial^\alpha\ell_x)\,
 \partial_x \left([\partial^\alpha,( \varrho^\eps)^{-1}]\Delta\ell\right)-
 \int_{\Omega}
 \frac{\partial^\alpha\ell_y}{\eps}\,
 \frac{\partial_y \left([\partial^\alpha,( \varrho^\eps)^{-1}]\Delta\ell\right)}
{\eps}.
\end{aligned}
\end{equation}
Here, by Leibniz's rule we have 
\begin{equation*}
\begin{aligned}
\partial_x \left(
 [\partial^\alpha,(\varrho^\eps)^{-1}]\Delta\ell
\right)
&=[\partial^\alpha,\partial_x(\varrho^\eps)^{-1}]\Delta\ell
 +[\partial^\alpha,(\varrho^\eps)^{-1}]\Delta\ell_x,\\
\frac1\eps\partial_y \left(
 [\partial^\alpha,(\varrho^\eps)^{-1}]\Delta\ell
\right)
&=\left[\partial^\alpha,
 \frac{\partial_y(\varrho^\eps)^{-1}}{\eps}\right]\Delta\ell
 +[\partial^\alpha,(\varrho^\eps)^{-1}]
 \Delta\left(\frac{\ell_y}{\eps}\right).
\end{aligned}
\end{equation*}
We apply the commutator estimate
$\|[\partial^\alpha,f]g\|_{\rL^2}
\le C\|f\|_{\rH^m}\|g\|_{\rH^{m-1}},
$ for $|\alpha| \leq m$
to each term. Together with \eqref{eqaux1} and
\autoref{prop:elliptic}, this yields
\begin{equation*}
\begin{aligned}
\|\partial_x \left(
 [\partial^\alpha,( \varrho^\eps)^{-1}]\Delta\ell
 \right)\|_{\rL^2}
&\le C\|\partial_x( \varrho^\eps)^{-1}\|_{\rH^{m}}
         \|\Delta\ell\|_{\rH^{m-1}}
 +C\|( \varrho^\eps)^{-1}\|_{\rH^{m}}
         \|\Delta\ell_x\|_{\rH^{m-1}}\le C\mathrm{E}_m^{1/2} .
\end{aligned}
\end{equation*}
and
\begin{equation*}
\begin{aligned}
\|\frac1\eps\partial_y \left(
 [\partial^\alpha,( \varrho^\eps)^{-1}]\Delta\ell
 \right)\|_{\rL^2}&\le C\|\frac{\partial_y( \varrho^\eps)^{-1}}{\eps}\|_{\rH^{m}}
             \|\Delta\ell\|_{\rH^{m-1}}
 +C\|( \varrho^\eps)^{-1}\|_{\rH^{m}}
      \|\Delta\frac{\ell_y}{\eps}\|_{\rH^{m-1}}\\
&\quad\le C \mathrm{E}_m+
 C\|\frac{\nabla\ell_y}{\eps}\|_{\rH^{m}}\ \le C \mathrm{E}_m+C \mathrm{D}_m^{1/2}.
\end{aligned}
\end{equation*}
Summing \eqref{eq:acoustic-coefficient-commutator} over
$|\alpha|\le m$ and using Young's inequality, we obtain, for
every $\eta>0$,
\begin{equation*}
\begin{aligned}
&\big|\sum_{|\alpha|\le m}\int_{\Omega}
  \partial^\alpha\bigl(\partial_{xx}\ell+\eps^{-2}\ell_{yy}\bigr)
   [\partial^\alpha,( \varrho^\eps)^{-1}]\Delta \ell\big|\le C \mathrm{E}_m^{1/2}(\mathrm{E}_m^{1/2}+\mathrm{E}_m+\mathrm{D}_m^{1/2})
\le \eta \mathrm{D}_m+C\mathrm{E}_m.
\end{aligned}
\end{equation*}
Here and below, constants arising from Young's inequality may
also depend on $\eta$.
We next estimate the transport terms. For later use, we
record a common bound for $f\in\rH^m$. By \eqref{eqaux2},
$\rH^m\hookrightarrow\rW^{1,\infty}$, and the commutator
estimate,
\begin{equation*}
\begin{aligned}
\|[\partial^\alpha,u^\eps\cdot\nabla]f\|_{\rL^2}
&\le C\bigl(\|\nabla u^\eps\|_{\rL^\infty}\|f\|_{\rH^m}
+\|u^\eps\|_{\rH^m}\|\nabla f\|_{\rL^\infty}\bigr)
\le C\|f\|_{\rH^m},
\qquad |\alpha|\le m.
\end{aligned}
\end{equation*}
Consequently,
\begin{equation}\label{eq:transport-energy-bound}
\begin{aligned}
&\big|\frac12\sum_{|\alpha|\le m}\int_\Omega
(\operatorname{div}u^\eps)|\partial^\alpha f|^2\big|
+\big|\sum_{|\alpha|\le m}\int_\Omega
[\partial^\alpha,u^\eps\cdot\nabla]f\,\partial^\alpha f\big|
\le C\|f\|_{\rH^m}^2.
\end{aligned}
\end{equation}
Applying \eqref{eq:transport-energy-bound} with
$f=\partial_t\ell-\Delta\ell/\varrho^\eps$ bounds the two
transport terms in \eqref{eq:acoustic-tested} by $C\mathrm{E}_m$.
It remains to estimate the source term. By \autoref{lem:Q},
we have
\begin{equation*}
\begin{aligned}
\big|
\sum_{|\alpha|\le m}
\int_{\Omega}\partial^\alpha (F-\partial_y G) \partial^\alpha( \partial_t\ell-\frac{\Delta \ell}{ \varrho^\eps })
\big|
&\le C\|F-\partial_y G\|_{\rH^{m}}\|\partial_t \ell-\frac{1}{ \varrho^\eps }\Delta \ell\|_{\rH^{m}}\\
&\le C(\mathrm{E}_m^{1/2}+\mathrm{D}_m^{1/2}+\eps)\mathrm{E}_m^{1/2}\le \eta \mathrm{D}_m+C(\mathrm{E}_m+\eps^2).
\end{aligned}
\end{equation*}

For the vertical derivative of the reference momentum residual,
integration by parts in $y$ and $t$ gives

\begin{equation*}
    \begin{aligned}
\int_{\Omega}
 \partial^\alpha\partial_y G\,
 \partial^\alpha \left(\ell_t-\frac{\Delta\ell}{ \varrho^\eps}\right)=-\frac{\d}{\d t}\int_{\Omega}
 \partial^\alpha G\,
 \partial^\alpha\ell_y+\int_{\Omega}
 \partial^\alpha\partial_tG\,
 \partial^\alpha\ell_y+\int_{\Omega}
 \partial^\alpha G\,
 \partial^\alpha\partial_y \left(\frac{\Delta\ell}{ \varrho^\eps}\right).
\end{aligned}
\end{equation*}
By \eqref{eq:G-bounds}, \eqref{eqaux1}, and
Cauchy-Schwarz, the term containing $\partial_tG$ satisfies
\begin{equation}\label{eq:G-time-bound}
\begin{aligned}
\big|\sum_{|\alpha|\le m}\int_\Omega
\partial^\alpha\partial_tG\,\partial^\alpha\ell_y\big|
&\le\|\partial_tG\|_{\rH^m}\|\ell_y\|_{\rH^m}
\le C\eps\mathrm{E}_m^{1/2}
\le C(\mathrm{E}_m+\eps^2).
\end{aligned}
\end{equation}
For the remaining term, we use
\begin{equation*}
\partial_y\left(\frac{\Delta\ell}{\varrho^\eps}\right)
=\frac{\Delta\ell_y-\ell_y\Delta\ell}{\varrho^\eps}.
\end{equation*}
Transferring one derivative to $G$ and applying
\eqref{eq:G-bounds}, \eqref{eqaux1}, the product estimate,
and \autoref{prop:elliptic}, we obtain
\begin{equation*}
\begin{aligned}
\big|\sum_{|\alpha|\le m}\int_{\Omega}
 \partial^\alpha G \,
 \partial^\alpha\partial_y \left(\frac{\Delta\ell}{ \varrho^\eps}\right)\big|
&\le C\|G\|_{\rH^{m+1}}
 \|\partial_y \left(\frac{\Delta\ell}{ \varrho^\eps}\right)\|_{\rH^{m-1}}\\&\le C\|\frac1{ \varrho^\eps}\|_{\rH^{m-1}}
 \left(\|\Delta\ell_y\|_{\rH^{m-1}}
       +\|\ell_y\|_{\rH^{m-1}}\|\Delta\ell\|_{\rH^{m-1}}\right)\le C\|\ell_y\|_{\rH^{m+1}}.
\end{aligned}
\end{equation*}
Hence, by \eqref{eq:ED} and Young's inequality,
\begin{equation*}
\begin{aligned}
C\|\ell_y\|_{\rH^{m+1}}
\le C\bigl(\|\ell_y\|_{\rH^{m}}+\|\nabla\ell_y\|_{\rH^{m}}\bigr)\le C\eps\left(\|\frac{\ell_y}{\eps}\|_{\rH^{m}}+
          \|\frac{\nabla\ell_y}{\eps}\|_{\rH^{m}}\right)\le C(\mathrm{E}_m+\eps^2)
    +\eta \mathrm{D}_m ,
\end{aligned}
\end{equation*} 
Summing \eqref{eq:acoustic-tested} over $|\alpha|\le m$ and
combining the preceding estimates proves the assertion, after choosing
the auxiliary Young parameters sufficiently small in terms of $\delta$.
\end{proof}

\noindent
The estimate in \autoref{lem:acoustic-energy} provides the
spatial dissipation for $\ell$ and its weighted vertical
derivative. We complement it by testing with $\partial_t\ell$
to obtain the remaining dissipation
$\|\nabla\partial_t\ell\|_{\rH^m}^2$. The terms containing
$\Delta\ell$ are controlled by \autoref{prop:elliptic} through
the acoustic quantity already included in $\mathrm{E}_m$.

\begin{lem}[$\partial_t\ell$ estimate]
\label{lem:time-energy}\mbox{}\\
Suppose that the bootstrap condition in \autoref{corboot} holds.
For every $\delta>0$, one has
\begin{equation*}
\begin{aligned}
\frac{\d}{\d t}\Biggl(
 \|\partial_t\ell\|_{\rH^m}^2
 +\|\partial_x\ell\|_{\rH^m}^2
 +\|\frac{\ell_y}{\eps}\|_{\rH^m}^2
 +2\sum_{|\alpha|\le m}\int_{\Omega}
 \partial^\alpha G
 \partial^\alpha\ell_y\Biggr)
 +\frac1C\|\nabla\partial_t\ell\|_{\rH^m}^2\le\delta\mathrm{D}_m+C_\delta(\mathrm{E}_m+\eps^2),
\end{aligned}
\end{equation*}
where $C>0$ depends only on $T$, $m$
and the initial data while $C_\delta >0$ depends additionally on $\delta$.
\end{lem}

\begin{proof}
Expanding the material derivative turns \eqref{eq:acoustic} into \begin{equation*}
\begin{aligned}
&(\partial_{t}+u^\eps\cdot\nabla)\partial_t\ell
      -\frac{1}{ \varrho^\eps}\Delta\partial_t \ell
      -\bigl(\partial_{xx}\ell+\eps^{-2}\ell_{yy}\bigr)=F+\div\left(\frac{u^\eps}{ \varrho^\eps}\Delta \ell\right)
      -(u^\eps\cdot\nabla( \varrho^\eps)^{-1})\Delta \ell ,
\end{aligned}
\end{equation*}
where we use \eqref{eq:inverse-continuity} and
\begin{equation*}
\frac{u^\eps}{\varrho^\eps}\cdot\nabla\Delta\ell
=\operatorname{div}\left(\frac{u^\eps}{\varrho^\eps}\Delta\ell\right)
-\operatorname{div}\left(\frac{u^\eps}{\varrho^\eps}\right)\Delta\ell.
\end{equation*}
Applying $\partial^\alpha$ for $|\alpha|\le m$ gives
\begin{equation*}
\begin{aligned}
&\quad\partial_{tt}\partial^\alpha \ell
  +u^\eps\cdot\nabla\partial_t\partial^\alpha \ell
  -\frac{1}{ \varrho^\eps}\Delta\partial_t\partial^\alpha \ell
  -\partial^\alpha\bigl(\partial_{xx} \ell+\eps^{-2}\ell_{yy}\bigr)\\
&=\partial^\alpha F+\div\partial^\alpha\left(\frac{u^\eps}{ \varrho^\eps}\Delta \ell\right)
       -\partial^\alpha\bigl((u^\eps\cdot\nabla( \varrho^\eps)^{-1})\Delta \ell\bigr)-[\partial^\alpha,u^\eps\cdot\nabla]\partial_t \ell
        +[\partial^\alpha,( \varrho^\eps)^{-1}]\Delta\partial_t \ell.
\end{aligned}
\end{equation*}
Multiplying by $\partial_t\partial^\alpha\ell$, integrating over
$\Omega$, and integrating by parts yields
\begin{equation}\label{eq:time-tested}
\begin{aligned}
&\quad\frac{1}2\frac{\d}{\d t}
  \left(\|\partial_t\partial^\alpha \ell\|_{\rL^2}^2+
        \|\partial_x\partial^\alpha \ell\|_{\rL^2}^2
       +\|\frac{\partial^\alpha \ell_y}{\eps}\|_{\rL^2}^2\right)
  +\int_{\Omega} \frac{1}{ \varrho^\eps}|\nabla\partial_t\partial^\alpha \ell|^2\\
&=\frac{1}2\int_{\Omega}(\div u^\eps)|\partial_t\partial^\alpha \ell|^2
      -\int_{\Omega}\partial_t\partial^\alpha \ell\,
\nabla( \varrho^\eps)^{-1}\cdot\nabla\partial_t\partial^\alpha \ell\\
&\quad-\int_{\Omega}[\partial^\alpha,u^\eps\cdot\nabla]\partial_t \ell\,
\partial_t\partial^\alpha \ell+\int_{\Omega}[\partial^\alpha,( \varrho^\eps)^{-1}]\Delta\partial_t \ell\,
\partial_t\partial^\alpha \ell
      +\int_{\Omega}\partial^\alpha F\,\partial_t\partial^\alpha \ell\\
&\quad-\int_{\Omega}\partial^\alpha\left(\frac{u^\eps}{ \varrho^\eps}\Delta \ell\right)\cdot
\nabla\partial_t\partial^\alpha \ell-\int_{\Omega}\partial^\alpha\bigl((u^\eps\cdot\nabla( \varrho^\eps)^{-1})\Delta \ell\bigr)
\,\partial_t\partial^\alpha \ell
\end{aligned}
\end{equation}
For the transport terms, \eqref{eq:transport-energy-bound}
with $f=\partial_t\ell$ gives a bound of $C\mathrm{E}_m$.
For the coefficient-gradient term, we use \eqref{eqaux1}.
Young's inequality gives, for every $\eta>0$,
\begin{equation*}
    \begin{aligned}
\big|\sum_{|\alpha|\le m}\int_{\Omega}
  \partial_t\partial^\alpha \ell\,\nabla( \varrho^\eps)^{-1}\cdot\nabla\partial_t\partial^\alpha \ell\big|
&\le C\|\partial_t \ell\|_{\rH^{m}}\|\nabla\partial_t \ell\|_{\rH^{m}}\le\eta\|\nabla\partial_t \ell\|_{\rH^{m}}^2+C\mathrm{E}_m.
\end{aligned}
\end{equation*}
Here and below, the constants arising from Young's inequality
may also depend on $\eta$.
For the diffusion commutator, we use the coefficient bound
from \eqref{eqaux1}, $\rH^{m-1}\hookrightarrow\rL^\infty$,
and the commutator estimate to obtain
\begin{equation*}
    \begin{aligned}
\big|\int_{\Omega}
   [\partial^\alpha,( \varrho^\eps)^{-1}]\Delta\partial_t \ell\,\partial_t\partial^\alpha \ell\big|&\le\|[\partial^\alpha,( \varrho^\eps)^{-1}]\Delta\partial_t \ell\|_{\rL^2}\|\partial_t \ell\|_{\rH^{m}}\\
&\le C\left(
  \|\nabla( \varrho^\eps)^{-1}\|_{\rL^\infty}\|\Delta\partial_t \ell\|_{\rH^{m-1}}
 +\|( \varrho^\eps)^{-1}\|_{\rH^{m}}\|\Delta\partial_t \ell\|_{\rL^\infty}\right)\|\partial_t \ell\|_{\rH^{m}}\\
&\le C\left(\|\nabla\partial_t \ell\|_{\rH^{m}}+\mathrm{E}_m^{1/2}\right) \mathrm{E}_m^{1/2}\le \eta\|\nabla\partial_t \ell\|_{\rH^{m}}^2+C\mathrm{E}_m.
\end{aligned}
\end{equation*}
For the source term, we first apply \autoref{lem:Q} and
Young's inequality to obtain
\begin{equation*}
\begin{aligned}
\big|\sum_{|\alpha|\le m}\int_\Omega
\partial^\alpha(F-\partial_yG)\,
\partial_t\partial^\alpha\ell\big|
\le\|F-\partial_yG\|_{\rH^m}
\|\partial_t\ell\|_{\rH^m}
\le\eta\mathrm{D}_m+C(\mathrm{E}_m+\eps^2).
\end{aligned}
\end{equation*}
For the remaining term $\partial_yG$, integration by parts
in $y$ and $t$ gives
\begin{equation*}
\begin{aligned}
\int_\Omega\partial^\alpha\partial_yG\,
\partial_t\partial^\alpha\ell
=-\int_\Omega\partial^\alpha G\,
\partial_t\partial^\alpha\ell_y=-\frac{\d}{\d t}\int_\Omega
\partial^\alpha G\,\partial^\alpha\ell_y
+\int_\Omega\partial^\alpha\partial_tG\,
\partial^\alpha\ell_y.
\end{aligned}
\end{equation*}
The last term is bounded by $C(\mathrm{E}_m+\eps^2)$
by \eqref{eq:G-time-bound}.
For the two remaining product terms, \autoref{prop:elliptic},
\eqref{eqaux1}, \eqref{eqaux2}, and the product estimate yield
\begin{equation*}
    \begin{aligned}
\big|\sum_{|\alpha|\le m}\int_{\Omega}\partial^\alpha\left(\frac{u^\eps}{ \varrho^\eps}\Delta \ell\right)
       \cdot\nabla\partial_t\partial^\alpha \ell\big|
&\le C\|\frac{u^\eps}{ \varrho^\eps}\Delta \ell\|_{\rH^{m}}\|\nabla\partial_t\ell\|_{\rH^{m}}\\
&\le C\|( \varrho^\eps)^{-1}\|_{\rH^{m}}\|u^\eps\|_{\rH^{m}}\|\Delta \ell\|_{\rH^{m}}
          \|\nabla\partial_t \ell\|_{\rH^{m}}\\
&\le\eta\|\nabla\partial_t \ell\|_{\rH^{m}}^2+C\mathrm{E}_m,
\end{aligned}
\end{equation*}
and
\begin{equation*}
    \begin{aligned}
\big|\sum_{|\alpha|\le m}\int_{\Omega}
  \partial^\alpha\bigl((u^\eps\cdot\nabla( \varrho^\eps)^{-1})\Delta \ell\bigr)
  \,\partial_t\partial^\alpha \ell\big|
\le C\|u^\eps\|_{\rH^{m}}\|\nabla( \varrho^\eps)^{-1}\|_{\rH^{m}}\|\Delta \ell\|_{\rH^{m}}
        \|\partial_t\ell\|_{\rH^{m}}\le C\mathrm{E}_m,
\end{aligned}
\end{equation*}
Finally, the positivity bound in \eqref{eqaux1} gives
\begin{equation*}
\sum_{|\alpha|\le m}\int_{\Omega} \frac{1}{ \varrho^\eps}|\nabla\partial_t\partial^\alpha \ell|^2
\ge \frac1C\|\nabla\partial_t \ell\|_{\rH^{m}}^2.
\end{equation*}
Summing \eqref{eq:time-tested} over $|\alpha|\le m$, moving
the time derivative of the $G$ pairing to the left, and combining
the preceding estimates, we choose
$\eta>0$ small enough to absorb the gradient terms and to bound the
remaining multiple of $\eta\mathrm{D}_m$ by $\delta\mathrm{D}_m$.
This proves the assertion.
\end{proof}

\section{Energy estimates and Proof of the main Theorem}\label{sec:limit2d-proof}
\noindent
In this section we close the energy estimates. More precisely,
we show that the bootstrap
condition in \autoref{corboot} extends to the prescribed time $T$ for
sufficiently small $\eps$.
We first complement the acoustic estimates with the weighted
higher order energy estimate.

\begin{lem}[$(V,\eps W) \in \rL^\infty_t \rH_x^{m+1} \cap \rL^2_t \rH^{m+2}_x$]\label{lem:velocity-energy}\mbox{}\\
Suppose that the bootstrap condition in \autoref{corboot} holds.
For every $\delta>0$, one has
\begin{equation*}
\frac{\d}{\d t}\|(\ell,V,\eps W)\|_{\rH^{m+1}}^2
+\frac1C\|\nabla(V,\eps W)\|_{\rH^{m+1}}^2
\le\delta\mathrm{D}_m+C_\delta(\mathrm{E}_m+\eps^2),
\end{equation*}
where $C>0$ depends only on $T$, $m$
and the initial data while $C_\delta >0$ depends additionally on $\delta$.
\end{lem}
\begin{proof}
For $|\alpha|\le m+1$, applying $\partial^\alpha$ to
\eqref{eq:errors} gives
\begin{equation}\label{eq:differentiated-weighted-system}
\left\{
\begin{aligned}
\partial_t\partial^\alpha \ell
+u^\eps\cdot\nabla\partial^\alpha \ell
+\div \partial^\alpha U
&=-\partial^\alpha(V\partial_x\log \varrho )
-[\partial^\alpha,u^\eps\cdot\nabla]\ell,
\\
\partial_t\partial^\alpha V
+u^\eps\cdot\nabla\partial^\alpha V
-\frac{\Delta\partial^\alpha V}{ \varrho^\eps}
+\partial_x\partial^\alpha \ell
&=\partial^\alpha\biggl(
\left(\frac{1}{ \varrho^\eps}-\frac{1}{ \varrho }\right)
\Delta v-U\cdot\nabla v
\biggr)
\\&\quad-[\partial^\alpha,u^\eps\cdot\nabla]V
+[\partial^\alpha,( \varrho^\eps)^{-1}]\Delta V,
\\
\partial_t\partial^\alpha W
+u^\eps\cdot\nabla\partial^\alpha W
-\frac{\Delta\partial^\alpha W}{ \varrho^\eps}
+\frac{\partial_y\partial^\alpha \ell}{\eps^2}
&=\partial^\alpha\biggl(
\left(\frac{1}{ \varrho^\eps}-\frac{1}{ \varrho }\right)
\Delta w-U\cdot\nabla w
\biggr) -\partial^\alpha G
\\&\quad-[\partial^\alpha,u^\eps\cdot\nabla]W
+[\partial^\alpha,( \varrho^\eps)^{-1}]\Delta W
.
\end{aligned}
\right.
\end{equation}
Testing the equations in \eqref{eq:differentiated-weighted-system}
by $\partial^\alpha\ell$, $\partial^\alpha V$, and
$\partial^\alpha(\eps^2 W)$, respectively, and integrating by
parts, we obtain the following identity
\begin{equation}\label{eq:weighted-tested-identity}
\begin{aligned}
&\quad\frac{1}2\frac{\d}{\d t}
 \left(\|\partial^\alpha \ell\|_{\rL^2}^2+\|\partial^\alpha V\|_{\rL^2}^2
+\|\partial^\alpha(\eps W)\|_{\rL^2}^2\right)
 +\int_{\Omega}\frac{1}{ \varrho^\eps}
 \left(|\nabla \partial^\alpha V|^2+|\nabla \partial^\alpha(\eps W)|^2\right)\\
&=\frac{1}2\int_{\Omega}(\operatorname{div}u^\eps)
\left(|\partial^\alpha \ell|^2+|\partial^\alpha V|^2+|\partial^\alpha(\eps W)|^2\right)
 -\sum_{X\in\{\ell ,V,\eps W\}}
  \int_{\Omega}[\partial^\alpha,u^\eps\cdot\nabla]X \partial^\alpha X\\
&\quad
 +\sum_{X\in\{V,\eps W\}}
  \int_{\Omega}[\partial^\alpha,( \varrho^\eps)^{-1}]\Delta X \partial^\alpha X
 -\sum_{X\in\{V,\eps W\}}
  \int_{\Omega}\partial^\alpha X(\nabla( \varrho^\eps)^{-1}\cdot\nabla \partial^\alpha X)\\
&\quad-\int_{\Omega}\partial^\alpha(V\partial_x\log \varrho )\,
\partial^\alpha \ell+\int_{\Omega}
\partial^\alpha\bigl(\left(\frac{1}{ \varrho^\eps}-\frac{1} \varrho \right)\Delta v-U\cdot\nabla v\bigr)
\partial^\alpha V\\
&\quad+\eps\int_{\Omega}
    \partial^\alpha\bigl(\left(\frac{1}{ \varrho^\eps}-\frac{1} \varrho \right)\Delta w-U\cdot\nabla w\bigr)
\,\partial^\alpha(\eps W)-\eps\int_{\Omega}\partial^\alpha G\,\partial^\alpha(\eps W).
\end{aligned}
\end{equation}
We estimate the right-hand side after summing over
$|\alpha|\le m+1$. By \eqref{eqaux2}, the divergence term satisfies
\begin{equation*}
\big|\frac12\sum_{|\alpha|\le m+1}\int_\Omega
(\operatorname{div}u^\eps)
\left(|\partial^\alpha\ell|^2+|\partial^\alpha V|^2
+|\partial^\alpha(\eps W)|^2\right)\big|
\le C\mathrm{E}_m.
\end{equation*}
For the transport commutators at order $m+1$, we use
\autoref{prop:Whigh} and \eqref{eq:ED}, which give
$\|u^\eps\|_{\rH^{m+1}}
\le C(1+\mathrm{E}_m^{1/2}+\mathrm{D}_m^{1/2})$.
Together with \eqref{eqaux2}, the commutator estimate and
$\mathrm{E}_m\le1$ yield, for $X\in\{\ell,V,\eps W\}$ and
$|\alpha|\le m+1$, that
\begin{equation*}
\begin{aligned}
\big|\int_\Omega
[\partial^\alpha,u^\eps\cdot\nabla]X\,\partial^\alpha X\big|
&\le\|[\partial^\alpha,u^\eps\cdot\nabla]X\|_{\rL^2}
\|X\|_{\rH^{m+1}}\\
&\le C\left(
\|\nabla u^\eps\|_{\rL^\infty}\|X\|_{\rH^{m+1}}
+\|u^\eps\|_{\rH^{m+1}}\|\nabla X\|_{\rL^\infty}
\right)\|X\|_{\rH^{m+1}}\\
&\le C(1+\mathrm{D}_m^{1/2})\mathrm{E}_m
\le\eta\mathrm{D}_m+C\mathrm{E}_m
\end{aligned}
\end{equation*}
for every $\eta>0$. Here and below, constants arising from
Young's inequality may also depend on $\eta$.
For the diffusion commutators, \eqref{eqaux1}, the commutator
estimate, and Sobolev embedding give, for $X\in\{V,\eps W\}$,
\begin{equation*}
\begin{aligned}
\big|\int_\Omega
[\partial^\alpha,(\varrho^\eps)^{-1}]\Delta X\,
\partial^\alpha X\big|
&\le
\|[\partial^\alpha,(\varrho^\eps)^{-1}]\Delta X\|_{\rL^2}
\|X\|_{\rH^{m+1}}\\
&\qquad\le C\left(
\|\nabla(\varrho^\eps)^{-1}\|_{\rL^\infty}
\|\Delta X\|_{\rH^m}
+\|(\varrho^\eps)^{-1}\|_{\rH^{m+1}}
\|\Delta X\|_{\rL^\infty}
\right)\|X\|_{\rH^{m+1}}\\
&\qquad\le C\mathrm{D}_m^{1/2}\mathrm{E}_m^{1/2}
\le\eta\mathrm{D}_m+C\mathrm{E}_m.
\end{aligned}
\end{equation*}
Similarly, the coefficient-gradient terms obey
\begin{equation*}
\begin{aligned}
\big|\sum_{|\alpha|\le m+1}\sum_{X\in\{V,\eps W\}}
\int_\Omega\partial^\alpha X
\bigl(\nabla(\varrho^\eps)^{-1}\cdot\nabla\partial^\alpha X\bigr)
\big|\le C\|(V,\eps W)\|_{\rH^{m+1}}
\|\nabla(V,\eps W)\|_{\rH^{m+1}}
\le\eta\mathrm{D}_m+C\mathrm{E}_m.
\end{aligned}
\end{equation*}
For the source in the continuity equation, the product estimate
and the regularity of the reference solution imply
\begin{equation*}
\begin{aligned}
\big|\int_\Omega\partial^\alpha(V\partial_x\log\varrho)
\,\partial^\alpha\ell\big|
\le\|V\partial_x\log\varrho\|_{\rH^{m+1}}
\|\ell\|_{\rH^{m+1}}
\le C\|V\|_{\rH^{m+1}}\|\ell\|_{\rH^{m+1}}
\le C\mathrm{E}_m.
\end{aligned}
\end{equation*}
Next, using \eqref{eqaux1} and \autoref{prop:Whigh}, we estimate
\begin{equation*}
\begin{aligned}
\big|\int_\Omega\partial^\alpha\biggl(
\left(\frac1{\varrho^\eps}-\frac1\varrho\right)\Delta v
-U\cdot\nabla v\biggr)\partial^\alpha V\big|
&\le C\biggl(
\left\|\frac1{\varrho^\eps}-\frac1\varrho\right\|_{\rH^{m+1}}
+\|U\|_{\rH^{m+1}}\biggr)\|V\|_{\rH^{m+1}}\\
&\le C(\mathrm{E}_m^{1/2}+\mathrm{D}_m^{1/2})
\mathrm{E}_m^{1/2}
\le\eta\mathrm{D}_m+C\mathrm{E}_m.
\end{aligned}
\end{equation*}
For the weighted vertical momentum term, \eqref{eqaux1}
and \eqref{eq:ED} give
\begin{equation*}
\begin{aligned}
\big|\eps\int_\Omega\partial^\alpha\biggl(
\left(\frac1{\varrho^\eps}-\frac1\varrho\right)\Delta w
-U\cdot\nabla w\biggr)\partial^\alpha(\eps W)\big|
\le C\biggl(
\eps\left\|\frac1{\varrho^\eps}-\frac1\varrho\right\|_{\rH^{m+1}}
+\|\eps U\|_{\rH^{m+1}}\biggr)
\|\eps W\|_{\rH^{m+1}}
\le C\mathrm{E}_m.
\end{aligned}
\end{equation*}
Finally, \eqref{eq:G-bounds} yields
\begin{equation*}
\big|\eps\int_\Omega\partial^\alpha G\,
\partial^\alpha(\eps W)\big|
\le C\eps\mathrm{E}_m^{1/2}
\le C(\mathrm{E}_m+\eps^2),
\end{equation*}
so that the positivity bound in \eqref{eqaux1} implies
\begin{equation*}
\sum_{|\alpha|\le m+1}\int_\Omega\frac1{\varrho^\eps}
\left(|\nabla\partial^\alpha V|^2
+|\nabla\partial^\alpha(\eps W)|^2\right)
\ge\frac1C\|\nabla(V,\eps W)\|_{\rH^{m+1}}^2.
\end{equation*}
Summing \eqref{eq:weighted-tested-identity} over
$|\alpha|\le m+1$, combining these estimates, and choosing
$\eta>0$ sufficiently small in terms of $\delta$ proves the assertion.
\end{proof}
\noindent
We are now in a position to proof bootstrap closure. Specifically we proof the following proposition.
\begin{prop}[Closure of the bootstrap]\label{prop:energy-closure}\mbox{}\\
Let $m\ge3$ and $0<T<\infty$, and suppose that the initial data
satisfy \autoref{asu:data}. There exist $\eps_0>0$ and $C>0$,
depending only on $T$, $m$, and the initial data, such that,
for every $0<\eps\le\eps_0$, the solution of \eqref{eq:epsCNS}
exists on $[0,T]$ and satisfies
\begin{equation*}
\sup_{0\le t\le T}\mathrm{E}_m(t)
+\int_0^T\mathrm{D}_m(t)\,\d t\le C\eps^2\le\frac12.
\end{equation*}
In particular, \autoref{corboot} holds with $\tau=T$.
\end{prop}

\begin{proof}
The matched initial data and the continuity equation give
$\ell(0)=V(0)=W(0)=\partial_t\ell(0)=0$, so that
$\mathrm{E}_m(0)=0$.
On an interval $[0,\tau]\subset[0,T]$ where the bootstrap
condition in \autoref{corboot} holds, adding the estimates in
\autoref{lem:acoustic-energy}, \autoref{lem:time-energy},
and \autoref{lem:velocity-energy} yields
\begin{equation*}
\begin{aligned}
&\frac{\d}{\d t}\left(
\mathrm{E}_m+
4\sum_{|\alpha|\le m}\int_\Omega
\partial^\alpha G\,\partial^\alpha\ell_y
\right)
+c_*\mathrm{D}_m
\le 3\delta\mathrm{D}_m+C_\delta(\mathrm{E}_m+\eps^2).
\end{aligned}
\end{equation*}
Here $c_*>0$ depends only on $T$, $m$, and the initial data,
and is independent of $\delta$.
Choosing $0<\delta\le c_*/6$ and absorbing
$3\delta\mathrm{D}_m$ into the left-hand side gives
\begin{equation*}
\frac{\d}{\d t}\left(
\mathrm{E}_m+
4\sum_{|\alpha|\le m}\int_\Omega
\partial^\alpha G\,\partial^\alpha\ell_y
\right)
+c\,\mathrm{D}_m
\le C(\mathrm{E}_m+\eps^2),
\end{equation*}
where $c=c_*/2>0$ and $\delta$ is now fixed.
It remains to control the $G$ term.
By \eqref{eq:G-bounds} and \eqref{eqaux1}, we observe that
\begin{equation*}
4\big|\sum_{|\alpha|\le m}\int_\Omega
\partial^\alpha G\,\partial^\alpha\ell_y\big|
\le C\eps\|\frac{\ell_y}{\eps}\|_{\rH^m}
\le C\eps\mathrm{E}_m^{1/2}
\le \frac12\mathrm{E}_m+C\eps^2.
\end{equation*}
Integrating the preceding differential inequality in time,
using the vanishing initial error and this bound we obtain
\begin{equation}\label{eq:closed}
\mathrm{E}_m(t)+\frac1C\int_0^t\mathrm{D}_m(s)\,\d s
\le C\int_0^t\mathrm{E}_m(s)\,\d s+C\eps^2,
\quad 0\le t\le\tau.
\end{equation}
Gr\"onwall's inequality, followed by substitution into
\eqref{eq:closed}, gives
\begin{equation}\label{eq:bootstrap-improvement}
\sup_{0\le t\le\tau}\mathrm{E}_m(t)
+\int_0^\tau\mathrm{D}_m(t)\,\d t\le C\eps^2,
\end{equation}
where $C$ depends only on $T$, $m$, and the initial data,
and is independent of $\tau$ and $\eps$.

Choosing $\eps_0>0$ such that $C\eps_0^2\le1/2$ show that
\begin{equation*}
    \sup_{0\le t\le\tau}\mathrm{E}_m(t) \leq \frac{1}{2},
\end{equation*}
and together with continuity of $\mathrm{E}_m$ this shows that the bootstrap condition \autoref{corboot} holds on an interval $[0,\tau+h]$ for some $h>0$ with the same bound. Now for fixed $\eps>0$, let $T^\eps_{\max}$ denote the maximal
existence time of the local smooth solution $(\varrho^\eps,u^\eps)$ of \eqref{eq:epsCNS}, then we conclude that 
\begin{equation*}
    \sup_{0\le t\le \min\{T,T^\eps_{\max}\}}\mathrm{E}_m(t) \leq \frac{1}{2}.
\end{equation*}
Now suppose that $T^\eps_{\max}\le T$.
By \eqref{eqaux1}, \eqref{eq:ED}, and
\eqref{eq:bootstrap-improvement}, there exist $M,c_0>0$ such that
\begin{equation*}
\sup_{0\le t<T^\eps_{\max}}
\bigl(\|\varrho^\eps(t)\|_{\rH^m}
+\|u^\eps(t)\|_{\rH^m}\bigr)\le M \ \text{ and } \
\inf_{[0,T^\eps_{\max})\times\Omega}\varrho^\eps\ge c_0.
\end{equation*}
For fixed $\eps>0$, the local existence theory used in
\autoref{maintheorem} for \eqref{eq:epsCNS}, together with persistence of smoothness,
therefore provides a time $h=h(\eps,M,c_0)>0$, independent
of $t_0<T^\eps_{\max}$, such that the smooth solution can be
restarted from $(\varrho^\eps(t_0),u^\eps(t_0))$ on
$[t_0,t_0+h]$.
Choosing $t_0$ sufficiently close to $T^\eps_{\max}$ gives
$t_0+h>T^\eps_{\max}$.
By uniqueness, the restarted solution agrees with the original
solution on their common interval and hence extends it beyond
$T^\eps_{\max}$, contradicting maximality.
Thus $T^\eps_{\max}>T$, and
\eqref{eq:bootstrap-improvement} holds with $\tau=T$.
\end{proof}
\noindent
We have now gathered all the tools to proof the main theorem \autoref{thm:limit2d}.

\begin{proof}[Proof of \autoref{thm:limit2d}]
Existence on $[0,T]$ follows from
\autoref{prop:energy-closure}, and uniqueness follows from
the local theory. By \autoref{prop:elliptic} and
\autoref{prop:energy-closure},
\begin{equation*}
\sup_{0\le t\le T}\|\ell(t)\|_{\rH^{m+2}}\le C\eps.
\end{equation*}
The identity $\varrho^\eps-\varrho=\varrho(e^\ell-1)$
and the product and composition estimates, using
\eqref{eqaux1}, consequently give
\begin{equation*}
\sup_{0\le t\le T}
\|\varrho^\eps(t)-\varrho(t)\|_{\rH^{m+2}}\le C\eps.
\end{equation*}
The definition of $\mathrm{E}_m$ controls $V$ in
$\rL^\infty(0,T;\rH^{m+1})$; \autoref{prop:Wlow}
controls $W$ in $\rL^\infty(0,T;\rH^m)$.
The dissipation and \autoref{prop:Whigh} give the corresponding
integrated bounds. Hence
\begin{equation*}
\sup_{0\le t\le T}
\bigl(\|V(t)\|_{\rH^{m+1}}+\|W(t)\|_{\rH^m}\bigr)
+\left(\int_0^T
\bigl(\|V\|_{\rH^{m+2}}^2+\|W\|_{\rH^{m+1}}^2\bigr)
\,\d t\right)^{1/2}\le C\eps.
\end{equation*}
Since $\|\ell\|_\infty\le C\eps$, reducing $\eps_0$ so that
$C\eps_0\le\log2$ gives
$\frac12\varrho\le\varrho^\eps\le2\varrho$.

For the improved vertical density estimate, use
$\partial_y\varrho^\eps=\varrho^\eps\ell_y$ and the coefficient
bounds in \eqref{eqaux1}. The product estimate, \eqref{eq:ED},
and \autoref{prop:energy-closure} then give
\begin{equation*}
\sup_{0\le t\le T}\|\partial_y\varrho^\eps(t)\|_{\rH^m}
+\left(\int_0^T
\|\partial_y\varrho^\eps(t)\|_{\rH^{m+1}}^2\,\d t
\right)^{1/2}\le C\eps^2.
\end{equation*}
Finally, squaring the estimate in \autoref{prop:ut} and
integrating, we use \autoref{prop:energy-closure} to obtain
\begin{equation*}
\int_0^T\|\partial_tV(t)\|_{\rH^m}^2\,\d t\le C\eps^2.
\end{equation*}
All constants depend only on $T$, $m$, and the initial data.
\end{proof}

\end{document}